\documentclass[12pt, letterpaper]{amsart}

\usepackage{xcolor}
\usepackage[T1]{fontenc}
\usepackage{lmodern,amssymb,amsthm,amsxtra,mathtools}
\usepackage{booktabs,array,enumitem,bm,needspace}
\usepackage{microtype}
\usepackage[hidelinks,bookmarksnumbered,bookmarksdepth=2]{hyperref}
\hypersetup{
 pdftitle={Spectral stability of small periodic Vlasov-Maxwell waves with coupled electric and magnetic fields},
 pdfsubject={Periodic VM and RVM equilibria, the coupled field equations and a spectral criterion for small waves}}
\allowdisplaybreaks[1]
\newtheorem{theorem}{Theorem}
\newtheorem{proposition}[theorem]{Proposition}
\newtheorem{lemma}[theorem]{Lemma}

\theoremstyle{definition}
\newtheorem{definition}{Definition}
\newtheorem{assumption}{Assumption}
\theoremstyle{remark}
\newtheorem{remark}[theorem]{Remark}
\theoremstyle{plain}

\numberwithin{equation}{section}
\numberwithin{theorem}{section}
\numberwithin{table}{section}

\newcommand{\R}{\mathbb R}\newcommand{\T}{\mathbb T}
\newcommand{\dd}{\,\mathrm d}\newcommand{\pa}{\partial}
\newcommand{\av}[1]{\langle #1\rangle}
\newcommand{\Rea}{\operatorname{Re}}
\newcommand{\supp}{\operatorname{supp}}\newcommand{\sgn}{\operatorname{sgn}}
\newcommand{\Cmode}{\mathcal C}\newcommand{\br}{\mathfrak b}
\newcommand{\crr}{\mathfrak c}\newcommand{\df}{\mathfrak d}
\newcommand{\IP}{\mathcal I}\newcommand{\JP}{\mathcal J}
\newcommand{\CP}{C_{\rm P}}\newcommand{\TT}{\mathfrak t}
\newcommand{\lead}[1]{\par\smallskip\noindent\emph{#1.}\enspace}
\newcommand{\Doi}[1]{\href{https://doi.org/#1}{doi:\nolinkurl{#1}}}
\title[Stability of periodic Vlasov--Maxwell electromagnetic equilibria]
{Spectral stability of 1.5D small periodic\\
Vlasov--Maxwell electromagnetic equilibria}
\date{}

\author{Katherine Zhiyuan Zhang}
\address{Department of Mathematics, Northeastern University}

\begin{document}

\begin{abstract}
We study small periodic equilibria with coupled electric and magnetic fields in the nonrelativistic and relativistic Vlasov--Maxwell systems with one space and two momentum variables (1.5D VM/RVM). For equilibria bifurcating from a homogeneous state at a simple first harmonic, we derive a criterion for spectral stability and instability under perturbations of the same period as the equilibria. The coefficients in the criterion can be computed explicitly from the critical homogeneous equilibrium and the parameter dependence of the particle distribution at the bifurcation point, without constructing the inhomogeneous equilibria.
\end{abstract}
\maketitle
\tableofcontents

\section{Introduction}\label{sec:intro}

A homogeneous equilibrium of the Vlasov--Maxwell system with one space and two momentum variables (1.5D) exists at
every spatial period. At a period $P_0$ the linearized
stationary equations admit a first harmonic $\cos(2\pi x/P_0)$, and a branch of small nonconstant equilibria can emerge. Do the inhomogeneous equilibria admit a growing perturbation of its own period? If so, how does the growth rate depend on the wave amplitude?

We study these questions for the 1.5D nonrelativistic (VM) and relativistic (RVM) systems. Even a weak electromagnetic field can trap particles with small longitudinal momentum. The longitudinal component of the magnetic force depends on the transverse velocity. It can thus reinforce the electric force for some particles and cancel it for others. This makes the distribution of transverse momentum relevant to trapping and stability.

In this paper, we consider equilibrium solutions bifurcating from a homogeneous state at a simple first harmonic. We will relate spectral stability and instability to the sign of a scalar obtained from the two field equations (Proposition~\ref{pr:cosinesign}), and compute its leading terms (of the small amplitude $\varepsilon$) to achieve stability and instability results for the small inhomogeneous equilibria (Theorem~\ref{th:main}).




\subsection{Periodic equilibria}\label{sec:introphys}
Let $x\in\R/P\mathbb Z$, $v=(v_1,v_2)\in\R^2$ and let $f^\pm(t,x,v)$
be the distributions of two species with charges $\pm1$ and equal masses. 
We set the common mass and the speed of light equal to one.
In both systems the equations for $f^\pm$, the electric field
$E=(E_1,E_2)$ and the magnetic field $B$ are
\begin{align}
 &\pa_t f^\pm+\hat v_1\pa_x f^\pm
  \ \pm(E_1+\hat v_2 B)\pa_{v_1}f^\pm
  \ \pm(E_2-\hat v_1 B)\pa_{v_2}f^\pm=0,\nonumber\\
 &\pa_x E_1=\rho,\qquad \pa_t E_1=-j_1,\qquad
 \pa_tE_2+\pa_xB=-j_2,\qquad \pa_tB+\pa_xE_2=0,\nonumber\\
 &(\rho,j)=\int_{\R^2}(1,\hat v)(f^+-f^-)\dd v .
 \label{eq:vm}
\end{align}
The particle velocity is $\hat v=\nabla_v T=v/m(T(v))$.
For $e=T(v)$ write $R(e)=|v|$. At zero longitudinal momentum
and transverse momentum $p$ set $e_*(p)=T(0,p)$,
$m_*(p)=m(e_*(p))$ and $U(p)=\hat v_2(0,p)$. The two velocity
laws give
\begin{equation}
\begin{array}{c|ccccc}
 &T(v)&m(e)&R(e)^2&e_*(p)=T(0,p)&U(p)=p/m_*(p)\\ \hline
 {\rm VM}& |v|^2/2&1&2e&p^2/2&p\\
 {\rm RVM}&\langle v\rangle&e&e^2-1&\sqrt{1+p^2}&p/\sqrt{1+p^2}.
\end{array}
\label{eq:law}
\end{equation}
Thus $\langle v\rangle=\sqrt{1+|v|^2}$,
$m_*(p)=[\partial_{v_1}^2T(0,p)]^{-1}$ and
$r(e,p)=\sqrt{R(e)^2-p^2}$ for $e>e_*(p)$ satisfies
$r(T(v),v_2)=|v_1|$ when $v_1\ne0$.

Let $k=2\pi/P$, $y=kx$, $\T=\R/(2\pi\mathbb Z)$ and
$Z=(\phi^0,\psi^0)$. For each charge $s=\pm1$ we consider equilibria of the form
\begin{subequations}\label{eq:eq}
\begin{equation}
 \begin{gathered}
 f^{0,s}(x,v)=\mu_q^s(e^s,p^s) , \qquad e^s=T(v)+s\phi^0(y),\qquad p^s=v_2+s\psi^0(y) ,
 \\
 E_1^0=-\partial_x\phi^0=-k\phi^0_y,\qquad
 E_2^0=0,\qquad B^0=\partial_x\psi^0=k\psi^0_y .
 \end{gathered}
 \label{eq:introinv}
\end{equation}
The energy $e^s$ and transverse canonical momentum $p^s$ are
constant along characteristics. 
Thus the stationary Vlasov equations hold, and $j_1^0=0$ by evenness in $v_1$.
The remaining Maxwell equations are
\begin{equation}
 \begin{aligned}
 -\partial_x^2Z=-k^2 Z_{yy}&=F_q(Z),\qquad F_q=(\rho_q,j_{2,q}),\\
 F_q(z)&=\sum_{s=\pm1}s\int_{\R^2}(1,\hat v_2)
             \mu_q^s(T(v)+s z_1,v_2+s z_2)\dd v .
 \end{aligned}
 \label{eq:introstat}
\end{equation}
\end{subequations}
Except where different profiles are explicitly considered, we take
$\mu_q^+=\mu_q^-=\mu_q$. The same function describes both directions
of motion at fixed $(e,p)$. It follows that $F_q$ is odd and $Z=0$
gives the homogeneous distribution $\mu_q(T(v),v_2)$.

Let $q$ be a parameter that ranges over an interval $I\subset\R$. We assume that $\mu_q$
is nonnegative and smooth in $(q,e,p)$ in a neighborhood of the
invariant values sampled by the equilibria, including energies below
$e_*(p)$ reached by trapped particles. The distributions and their
derivatives have uniformly compact momentum support. At an endpoint
we use a smooth extension in $q$ and retain only parameters in $I$.
For example, $\mu_q=q\mu$ with $q>0$ varies the common density. The parameter
is fixed in the evolution problem. We write
\[
 \mu_e^s=\partial_e\mu_q(e^s,p^s),\quad
 \mu_p^s=\partial_p\mu_q(e^s,p^s),\quad
 w_q=-\partial_e\mu_q,\quad W_q(v)=w_q(T(v),v_2).
\]
\begin{definition}\label{def:family}
For the common profile $\mu_q$, let $\mathcal Z(q,k)$ be the family
of solutions of \eqref{eq:introstat} which are even and change sign
after translation by half a period,
\[
 \mathcal Z(q,k)=
 \{Z\in C^2(\T;\R^2): -k^2 Z''=F_q(Z),\
                       Z(-y)=Z(y)=-Z(y+\pi)\}.
\]
We call $Z$ a \emph{coupled electromagnetic wave} if
\begin{equation}
 \phi^0\not\equiv0,\quad\psi^0\not\equiv0,
 \qquad\text{equivalently}\qquad E_1^0\not\equiv0,\quad B^0\not\equiv0 .
 \label{eq:coupled}
\end{equation}
\end{definition}
In this paper, we consider spectral stability and instability of time-independent waves described in Definition~\ref{def:family}. Sections~\ref{sec:intro}--\ref{sec:gapcase} concern the waves
\eqref{eq:coupled}. We impose no symmetry on $\mu_q$ in $p$.

\subsection{Bifurcation from the first Fourier mode}\label{sec:bif}
At the homogeneous state write $\mu_p=\partial_p\mu_q(T(v),v_2)$. Integrating
$\partial_{v_2}[\mu_q(T(v),v_2)]=-\hat v_2 W_q+\mu_p$ gives
$\int\mu_p\dd v=\int\hat v_2 W_q\dd v$. Thus
\begin{equation}
 DF_q(0)=\begin{pmatrix}-M&V\\-V&J\end{pmatrix},
 \qquad (M,V,J)=2\int_{\R^2}(W_q,\hat v_2 W_q,\hat v_2\mu_p)\dd v .
 \label{eq:jac}
\end{equation}
Fix $q_*\in I$, $P_0>0$ and $k_0=2\pi/P_0$. Unless $q$ is indicated
we evaluate the coefficients at $q_*$. Write $K=k_0^2$.

\begin{assumption}[First Fourier mode]\label{ass:first}
The matrix $DF_{q_*}(0)$ on $\R^2$ has $K$ as an algebraically
simple eigenvalue and has no eigenvalue $n^2K$ for $n=3,5,\ldots$.
\end{assumption}
\begin{remark}[Genericity of Assumption~\ref{ass:first}]
The simplicity and nonresonance conditions in
Assumption~\ref{ass:first} are generic among homogeneous
equilibria for which the first Fourier mode is neutral.
Indeed, by \eqref{eq:jac}--\eqref{eq:Kother}, their failure
requires either
\[
 (M+J)^2=4V^2
 \qquad\text{or}\qquad
 K_{\rm o}=n^2K
 \quad\text{for some } n=3,5,\ldots.
\]
In particular, the nonresonance condition holds automatically
when $K_{\rm o}<K$. The existence of a positive eigenvalue
$K$ of $DF_{q_*}(0)$ determines whether a critical period
$P_0=2\pi/\sqrt{K}$ exists.
\end{remark}
In Definition~\ref{def:family} the spatial harmonics are
$\cos(ny)$ for odd $n\ge1$. The matrix of the linearized stationary
equation on each such harmonic is $n^2K I-DF_{q_*}(0)$. Denote the
other eigenvalue of $DF_{q_*}(0)$ by $K_{\rm o}$. Then
\begin{equation}
 \begin{aligned}
 K_{\rm o}&=\operatorname{tr}DF_{q_*}(0)-K=J-M-K,\\
 \det(n^2K I-DF_{q_*}(0))&=(n^2K-K)(n^2K-K_{\rm o}).
 \end{aligned}
 \label{eq:Kother}
\end{equation}
Thus $K_{\rm o}$ determines which spatial harmonics can be neutral in the second direction. The temporal growth rate $\lambda$ enters the separate problem \eqref{eq:linearized}. The simplicity of the eigenvalue gives $K_{\rm o}\ne K$. The stronger condition $K_{\rm o}<K$ of Proposition~\ref{pr:cosinesign} gives $n^2K-K_{\rm o}>0$ for
every $n\ge1$. 

Let $DF_{q_*}(0)l=Kl$ and $G_0=\operatorname{diag}(-1,1)$.
By \eqref{eq:jac}, $G_0DF_{q_*}(0)$ is symmetric, so $G_0l$ is a
left eigenvector. If $(G_0l)\cdot l=0$, then $l$ would belong to
the range of $DF_{q_*}(0)-KI$, contradicting the simplicity of $K$. Normalize the component of larger absolute value by $l_j=1$ and set
\[
 \sigma_l=\sgn(l_2^2-l_1^2),\qquad \chi=|l_2^2-l_1^2|>0,\qquad
 \ell=\sigma_l G_0l/\chi,\qquad \ell\cdot l=1 .
\]

Let $K(q)$ be the simple eigenvalue of $DF_q(0)$ near $K$.
The change of period
involves the third derivative of $F_{q_*}$ in the direction $l$,
\begin{equation}
 \begin{aligned}
 H_3 &= \sigma_l(G_0l)\cdot D^3F_{q_*}(0)[l,l,l]\\
     &= 2\sigma_l\int_{\R^2}(l_2\hat v_2-l_1)
        \big[(l_1\partial_e+l_2\partial_p)^3\mu_{q_*}\big](T(v),v_2)\dd v .
 \end{aligned}
 \label{eq:introHthree}
\end{equation}

In this paper, we analyze spectral stability and instability of small equilibrium solutions that branch out from homogeneous equilibria as described in the proposition below.
\begin{proposition}\label{pr:branch}\normalfont
Under Assumption~\ref{ass:first}, the nonzero solutions in
$\mathcal Z(q,k)$ near $(q_*,k_0,0)$ at fixed $q=q_*$ form a
single local branch with wave
number $k=k_\varepsilon(q_*)$. At fixed $k=k_0$ the same holds with
$q=q(\varepsilon)$ if $K'(q_*)\ne0$, retaining only
$q(\varepsilon)\in I$. On either branch the signed amplitude
$\varepsilon=(Z_\varepsilon)_j(0)$ gives
\begin{subequations}\label{eq:branch}
\begin{gather}
 Z_\varepsilon(y)=\varepsilon l\cos y+O_{C^2}(|\varepsilon|^3),\quad
 \delta=K(q)-k^2=-\frac{H_3}{8\chi}\varepsilon^2+O(\varepsilon^4),
 \label{eq:introbranch}\\
 q(\varepsilon)=q_*+q_2\varepsilon^2+O(\varepsilon^4),\quad
 q_2=\begin{cases}
 0 & (q=q_*),\\
 -H_3/(8\chi K'(q_*)) & (k=k_0).
 \end{cases}
 \label{eq:branchq}
\end{gather}
\end{subequations}
The least period is $P=2\pi/k$. Changing the sign of $\varepsilon$
translates the wave by half a period. If $V\ne0$, every sufficiently
small nonzero member satisfies \eqref{eq:coupled}. If $n^2K$ is
also excluded for $n=0,2,4,\ldots$, these branches exhaust, up to
translation, all nearby nonconstant solutions of \eqref{eq:eq} with
the corresponding parameter held fixed, without imposing the two
spatial symmetries.
\end{proposition}

\begin{proof}
Definition~\ref{def:family} selects the odd cosines, and oddness of
$F_q$ preserves this space. Under Assumption~\ref{ass:first}, apply
Proposition~\ref{pr:smallwaves}(iii) in the \hyperref[app:stationary]{appendix}
with $n_0=1$. Since
$\ell\cdot D^3F_{q_*}(0)[l,l,l]=H_3/\chi$ by \eqref{eq:introHthree},
smooth dependence on $q$ in \eqref{eq:allodd} gives
\[
 k_\varepsilon(q)^2=K(q)+\frac{H_3}{8\chi}\varepsilon^2
                  +O\big(|q-q_*|\varepsilon^2+\varepsilon^4\big).
\]
This gives \eqref{eq:branch} at $q=q_*$. At $k=k_0$ and
$K'(q_*)\ne0$, the unique even solution has
$q(\varepsilon)-q_*=O(\varepsilon^2)$. Hence
\[
 K'(q_*)\big(q(\varepsilon)-q_*\big)
    =-\frac{H_3}{8\chi}\varepsilon^2+O(\varepsilon^4).
\]
Since $l_j(q)=1$ fixes the normalization,
$l(q(\varepsilon))=l+O(\varepsilon^2)$, proving \eqref{eq:introbranch}.
Proposition~\ref{pr:smallwaves}(ii)--(iii) gives the period and translation.
If $V\ne0$, neither coordinate vector is an eigenvector in \eqref{eq:jac}.
Hence $l_1l_2\ne0$, and \eqref{eq:introbranch} implies \eqref{eq:coupled}.
Excluding $n^2K$ also for even $n\ge0$ leaves only $n_0=1$ neutral
and makes $DF_{q_*}(0)$ invertible. Proposition~\ref{pr:smallwaves}(ii)
then applies to all nearby nonconstant waves up to translation.
\end{proof}

\subsection{Growing modes and the dispersion relation}\label{sec:introtheorem}
We test spectral stability against all perturbations of period $P$.

\lead{The space of perturbations}
Let $H_P^r=H^r(\R/P\mathbb Z;\mathbb C)$, $L_P^2=H_P^0$, and use
the subscript $0$ for zero mean. With $y=kx\in\T$, we use
\[
 \av h=\frac1P\int_0^P h(x)\dd x
       =\frac1{2\pi}\int_0^{2\pi}h(y)\dd y,\quad
 (h,g)=\av{h\bar g},\quad \dd\Gamma_0=\frac{\dd x}{P}\dd v .
\]
Thus $\|h\|_{H_P^1}^2=\|h\|^2+k^2\|h_y\|^2$ with $\|\cdot\|$
the spatial $L^2$ norm. We use this pairing for duality, with
$H_P^{-1}=(H_P^1)^*$ the anti-dual. Write $H^r=H^r(\T)$ in $y$.

For $d>3$ let $L_d^2=L^2(\langle v\rangle^{2d}\dd\Gamma_0)$.
With $f=(f^+,f^-)$ and $\rho(f),j(f)$ as in \eqref{eq:vm}, set
\[
 \begin{aligned}
 \mathcal X_d&=\{(f,E_1,E_2,B)\in (L_d^2)^2\times(L_P^2)^3:
       \ \partial_x E_1=\rho(f),\ \av B=0\},\\
 D^s&=\hat v_1\partial_x+s(E_1^0+\hat v_2 B^0)\partial_{v_1}
                        -s\hat v_1 B^0\partial_{v_2},\\
 \mathcal D(\mathcal G_\varepsilon)
   &=\{(f,E_1,E_2,B)\in\mathcal X_d:
      D^sf^s\in L_d^2\ (s=\pm1),\quad E_2,B\in H_P^1\}.
 \end{aligned}
\]
For $(f,E_1,E_2,B)\in\mathcal D(\mathcal G_\varepsilon)$ define
\begin{equation}
 \mathcal G_\varepsilon
 \begin{pmatrix}f\\ E_1\\ E_2\\ B\end{pmatrix}
 =
 \begin{pmatrix}
 \big(-D^sf^s-s(E_1+\hat v_2 B,E_2-\hat v_1 B)\cdot\nabla_v f^{0,s}\big)_{s=\pm1}\\
 -j_1(f)\\ -\partial_x B-j_2(f)\\ -\partial_x E_2
 \end{pmatrix}.
 \label{eq:generator}
\end{equation}
Thus $\mathcal G_\varepsilon$ is the linearized generator on
$\mathcal X_d$ with the product norm. Derivatives are distributional.
Gauss's law gives $E_1\in H_P^1$. We fix the mean magnetic flux
and allow both electric field means.

\Needspace{7\baselineskip}
By spectral stability we mean $\sigma(\mathcal G_\varepsilon)\cap
\{\Rea\lambda>0\}=\varnothing$. By Section~\ref{sec:resolvent}
every spectral point in this half-plane gives a growing mode
$e^{\lambda t}(f,E_1,E_2,B)$, with a nonzero vector in
$\mathcal D(\mathcal G_\varepsilon)$. The mode is \emph{purely growing}
if $\lambda>0$ is real. Substituting
$\nabla_v f^{0,s}=\mu_e^s\hat v+\mu_p^s(0,1)$ into
\eqref{eq:generator} gives the eigenvalue equations
\begin{equation}
 \begin{aligned}
 (\lambda+D^s) f^s
   &=-s\mu_e^s(\hat v_1E_1+\hat v_2 E_2)
               -s\mu_p^s(E_2-\hat v_1B),\\
 \partial_x E_1&=\rho,\qquad \lambda E_1=-j_1,\\
 \lambda E_2+\partial_xB&=-j_2,\qquad \lambda B+\partial_x E_2=0 .
 \end{aligned}
 \label{eq:linearized}
\end{equation}
The two magnetic terms containing $\mu_e^s$ cancel.

\lead{The spaces of potentials}
For $\Rea\lambda>0$ we write
\[
 X=(\phi,\psi,b)\in\mathcal V
    =H_{P,0}^1\oplus H_P^1\oplus\mathbb C,\qquad
 E_1=-\phi_x-\lambda b,\quad E_2=-\lambda\psi,\quad B=\psi_x .
\]
In particular $\av{E_1}=-\lambda b$ and $\av{E_2}=-\lambda\av\psi$.
Section~\ref{sec:resolvent} treats the field equations on $\mathcal V$.
To follow the neutral cosine, put
\[
 \mathcal H^r=\{h\in H_P^r:h(-x)=h(x),\ h(x+P/2)=-h(x)\},
 \quad \mathcal X=\mathcal H^1\oplus\mathcal H^1 .
\]
For $r=0,1,2$ the space $\mathcal H^r$ contains only the cosines
$\cos(ny)$ with $n$ odd.
The half-period translation exchanges species, and reflection
$(x,v_1)\mapsto(-x,-v_1)$ preserves the equilibrium transport.
Hence the field equations preserve this subspace with $b=0$.
In particular the mean longitudinal equation is automatic there.
At bifurcation both $l\sin y$ and $l\cos y$ are neutral.
Translation preserves the odd solution $\partial_xZ_\varepsilon$.
We follow the even one in $\mathcal X$ by writing
$X=(\phi,\psi)$ and $H_X=\hat v_2\psi-\phi$.
Since $D^s\phi=\hat v_1\phi_x$ and $D^s\psi=\hat v_1\psi_x$,
\eqref{eq:linearized} gives
\[
 (\lambda+D^s)(f^s-s\mu_p^s\psi-s\mu_e^s\phi)
              =s\lambda\mu_e^s H_X .
\]
Both derivatives of $\mu_q$ are constant along the characteristic
$(X^s(t;x,v),V^s(t;x,v))$ of $D^s$.

\lead{The particle averages}
For a weight function $a(x,v)\ge0$, write
$L^2_a=L^2(a\,\dd\Gamma_0)$, identifying functions equal
$a\,\dd\Gamma_0$-almost everywhere. For orbit averages we use
$L^2_{|\mu_e^s|}$ even when $\mu_e^s$ changes sign. Put
\begin{equation}
 \begin{aligned}
 \mathcal Q_s^\lambda h(x,v)&=\int_{-\infty}^0\lambda e^{\lambda t}
        h(X^s(t;x,v),V^s(t;x,v))\dd t,\qquad \Rea\lambda>0,\\
 \mathcal P^s h(x,v)&=\lim_{\tau\to\infty}\frac1\tau\int_0^\tau
        h(X^s(t;x,v),V^s(t;x,v))\dd t,\qquad
        \mathcal Q_s^0=\mathcal P^s .
 \end{aligned}
 \label{eq:introQ}
\end{equation}
The flow preserves $|\mu_e^s|\dd\Gamma_0$. In $L^2_{|\mu_e^s|}$,
$D^s$ is the skew-adjoint generator of composition with this flow,
$\mathcal P^s$ is the orthogonal projection onto $\ker D^s$, and
$\mathcal Q_s^\lambda=\lambda(\lambda+D^s)^{-1}$. The limit in
\eqref{eq:introQ} holds in this space and almost everywhere.
The sign of $\mu_e^s$ is retained in the equations. Integration
along characteristics and substitution into Maxwell's equations give
\begin{equation}
 \begin{aligned}
 f_\lambda^s[X]&=s\{\mu_p^s\psi+\mu_e^s(\phi+\mathcal Q_s^\lambda H_X)\},\\
 R_1(X)&=-k^2\phi_{yy}-\sum_s s\int_{\R^2}f_\lambda^s[X]\dd v,\\
 R_2(X)&=\lambda^2\psi-k^2\psi_{yy}
                -\sum_s s\int_{\R^2}\hat v_2f_\lambda^s[X]\dd v .
 \end{aligned}
 \label{eq:firstrows}
\end{equation}
For $X\in\mathcal X$ the two residuals are in $(\mathcal H^1)^*$,
and for $X\in(\mathcal H^2)^2$ they are in $\mathcal H^0$.
The equations are $R_1(X)=R_2(X)=0$. The remaining Maxwell
equation follows by charge conservation and the mean condition.
At $\lambda=0$ we use the strong limit
$\mathcal Q_s^\lambda\to\mathcal P^s$ as real $\lambda\downarrow0$.

\lead{The first cosine}
Let $\Cmode=\sqrt2\cos y$, so $(\Cmode,\Cmode)=1$.
Recall $l_j=1$ from Section~\ref{sec:bif}. Put
\begin{equation}
 X_0=l\Cmode,\qquad
 \mathcal Y_l=\{Y\in\mathcal X:(Y_j,\Cmode)=0\}.
 \label{eq:introY}
\end{equation}
Then $\mathcal X=\mathbb C X_0\oplus\mathcal Y_l$, since the
coefficient of $X_0$ is $(X_j,\Cmode)$. We solve the field equations
against tests in $\mathcal Y_l$ and evaluate the remaining equation
against $X_0$ to define the scalar $S_{\rm c}$ by
\begin{equation}
 \begin{aligned}
 X-X_0&\in\mathcal Y_l,\qquad
   (R_2(X),Y_2)-(R_1(X),Y_1)=0\quad(Y\in\mathcal Y_l),\\
 S_{\rm c}(\lambda,\varepsilon)&=\sigma_l
   \{l_2(R_2(X),\Cmode)-l_1(R_1(X),\Cmode)\}.
 \end{aligned}
 \label{eq:commonresidual}
\end{equation}
The subscript $\mathrm c$ refers to the cosine. Section~\ref{sec:reduction}
proves that \eqref{eq:commonresidual} determines $X$ uniquely for small
$|\varepsilon|$ and small real $\lambda\ge0$, and gives the formula
\eqref{eq:fullblocks} for $S_{\rm c}$.

\Needspace{16\baselineskip}
\subsection{A criterion for spectral stability and instability}\label{sec:sign}

Write $w^s=w_\varepsilon^s=-\mu_e^s$ on the wave.
The next proposition relates the sign of $S_{\rm c}(0,\varepsilon)$
to spectral stability on $\mathcal X_d$. Its proof is provided in
Section~\ref{sec:proofsign}.

\begin{proposition}\label{pr:cosinesign}\normalfont
Let $Z_\varepsilon$ be a coupled wave \eqref{eq:coupled} on either
branch of Proposition~\ref{pr:branch}, $0<|\varepsilon|\ll1$.
Define $S_{\rm c}$ by \eqref{eq:commonresidual}. Assume $K_{\rm o}<K$.
\begin{enumerate}[label=\textup{(\alph*)},leftmargin=*]
\item If $S_{\rm c}(0,\varepsilon)<0$, there is a purely growing mode.
The weights $w^s$ may change sign.
\item Suppose $w^s(x,v)\ge0$ for every $(x,v)$ and both species.
Then
\begin{equation}
  Z_\varepsilon\text{ is spectrally stable on }\mathcal X_d
        \quad\Longleftrightarrow\quad S_{\rm c}(0,\varepsilon)\ge0 .
  \label{eq:iff}
\end{equation}
\end{enumerate}
For either ordering of $K$ and $K_{\rm o}$, equality
$S_{\rm c}(0,\varepsilon)=0$ gives a nonzero even solution of the
static field equations independent of the odd translation mode.
This last assertion requires no sign condition.
\end{proposition}

\begin{remark}
If $w^s$ changes sign, Proposition~\ref{pr:cosinesign} gives no
stability conclusion from $S_{\rm c}(0,\varepsilon)\ge0$ alone.
\end{remark}


\subsection{Main results}\label{sec:main}
With $w_q=-\partial_e\mu_q$ and $q_2$ from \eqref{eq:branchq}, set
\begin{equation}
 \begin{gathered}
 W(v)=w_{q_*}(T(v),v_2),\qquad w_*(p)=W(0,p),\qquad
 w_\varepsilon^s(x,v)=w_{q(\varepsilon)}(e^s,p^s),\\
 (\alpha,\alpha_2,w_{q,2})(p)
 =\left.\big(\partial_e w_q,\tfrac12\partial_e^2 w_q,
             q_2\partial_q w_q\big)(e,p)\right|_{q=q_*,\,e=e_*(p)} .
 \end{gathered}
 \label{eq:introtrace}
\end{equation}
For the eigenvector $l$, set 
\[
b_l(v)=l_2\hat v_2-l_1 , \qquad d_l(p)=|b_l(0,p)|=|l_2U(p)-l_1| . 
\]
On $\T\times\R$ put
\[
 H_{\rm P}(y,z)=\tfrac12 z^2-\cos y,\qquad
 D_{\rm P}=z\partial_y-\sin y\,\partial_z,\qquad
 \dd\Gamma=\frac{\dd y\,\dd z}{2\pi}.
\]
Let $\Phi_{\rm P}^{\theta}$ be the flow of $\dot y=z$, $\dot z=-\sin y$.
For $H_{\rm P}\notin\{-1,1\}$ let $T_{\rm P}(y,z)$ be the least
positive period of the orbit through $(y,z)$ on the cylinder.
For continuous $g$ define
\begin{equation}
 (\mathcal P_{\rm pend}g)(y,z)
 =\frac{1}{T_{\rm P}(y,z)}
   \int_0^{T_{\rm P}(y,z)}g\big(\Phi_{\rm P}^{\theta}(y,z)\big)\dd\theta .
 \label{eq:pendaverage}
\end{equation}
Thus $\mathcal P_{\rm pend}$ is the time average along each regular
orbit of $D_{\rm P}$. For $-1<H_{\rm P}<1$ the average includes
both legs of the oscillation. For $H_{\rm P}>1$ it covers one turn
with the sign of $z$ fixed. The two exceptional levels have measure
zero. With $\Cmode=\sqrt2\cos y$ set
\begin{gather}
 (\CP,C_1)=\int_{\T\times\R}(1,H_{\rm P})
                 |\mathcal P_{\rm pend}\Cmode|^2\dd\Gamma,\notag\\
 \IP=2\sigma_l\int_{\R}w_*\sqrt{m_*}\,d_l^{5/2}\dd p,\qquad
 \JP=2\sigma_l\int_{\R}w_* m_*d_l^2\dd p, \label{eq:IJ}\\
 D_{3/2,l}=2\sigma_l C_1\int_{\R}\alpha\sqrt{m_*}\,d_l^{7/2}\dd p .
 \label{eq:slopemoment}
\end{gather}
When $j=2$, take $\zeta=l_1$, so $l=(\zeta,1)$ and $|\zeta|<1$.
In this case write \hyperref[par:Izeta]{$\IP_\zeta,\JP_\zeta$}
for $\IP,\JP$. For $e>e_*(p)$, set
\begin{equation}
 H_l(e,p)=\frac1{m(e)}
 \left[l_2^2-l_1^2m'(e)+\frac{(l_2p-l_1m(e))^2}{r(e,p)^2}\right].
 \label{eq:introc}
\end{equation}
For $w_*\equiv0$, define $\br$ and, if also $\alpha\equiv0$, the coefficients
$\crr$ and $\df$ by
\begin{gather}
 \begin{aligned}
 \br&=\sigma_l\left[l_2^2+\frac2K\int_{\R^2} W(v)
                     \frac{b_l(v)^2}{\hat v_1^2}\dd v\right],\\
 \crr&=-\frac{H_3}{4}+\sigma_l\int_{\R^2} W(v)H_l(T(v),v_2)^2\dd v , \qquad \text{($H_3$ is given in \eqref{eq:introHthree})} 
 \end{aligned}
 \label{eq:bc}\\[2pt]
 \begin{aligned}
 \df&=2\sigma_l\int_{\R}\!\sqrt{m_*}
       \left(C_2\alpha_2 d_l^{9/2}+\CP w_{q,2} d_l^{5/2}\right)\dd p,\\
 C_2&=\tfrac98\int_{\T\times\R}|\mathcal P_{\rm pend}\cos(2y)|^2\dd\Gamma .
 \end{aligned}
 \label{eq:zfraction}
\end{gather}

\begin{theorem}\label{th:main}\normalfont
Under Assumption~\ref{ass:first}, let
$Z_\varepsilon=(\phi_\varepsilon^0,\psi_\varepsilon^0)\in\mathcal Z(q,k)$
be a coupled wave \eqref{eq:coupled} on a branch of
Proposition~\ref{pr:branch}, $0<|\varepsilon|\ll1$. The two species
in \eqref{eq:eq} have the same profile $\mu_q$ in VM or RVM.
Take $q=q_*$ and $P=2\pi/k_\varepsilon(q_*)$, or $P=P_0$ and
$q=q(\varepsilon)\in I$ with $K'(q_*)\ne0$. The perturbations have
period $P$. We use $K_{\rm o}$ from \eqref{eq:Kother}, $S_{\rm c}$
from \eqref{eq:commonresidual} and the derivatives in \eqref{eq:introtrace}.

\smallskip
\noindent\textup{(i)} \emph{General energy derivative.}
No sign or vanishing condition is imposed on $W$ or $w_\varepsilon^s$,
near $v_1=0$ or away from it. For arbitrary $w_*$,
\begin{equation}
 S_{\rm c}(0,\varepsilon)=C_{\rm P}\IP\,|\varepsilon|^{1/2}+o(|\varepsilon|^{1/2}) .
 \label{eq:thmstatictrace}
\end{equation}
If $\IP\JP<0$, there is a purely growing mode with
\[
     c_1 k\sqrt{|\varepsilon|}<\lambda_\varepsilon<c_2 k\sqrt{|\varepsilon|},
     \qquad 0<c_1<c_2 ,
\]
where $c_1,c_2$ are independent of $\varepsilon$.

\smallskip
\noindent\textup{(ii)} \emph{Vanishing at $v_1=0$ in the critical
homogeneous state.}
Suppose $w_*(p)=-\partial_e\mu_{q_*}(e_*(p),p)=0$ for every $p$.
The derivative may be nonzero arbitrarily close to this curve.
There is no sign restriction away from it and no vanishing or sign condition on $w_\varepsilon^s$. We have the expansions
\begin{subequations}
\begin{align}
 S_{\rm c}(0,\varepsilon)&=D_{3/2,l}|\varepsilon|^{3/2}+o(|\varepsilon|^{3/2}), \label{eq:linearzero}\\
 S_{\rm c}(0,\varepsilon)&=\crr \varepsilon^2+\df |\varepsilon|^{5/2}+o(|\varepsilon|^{5/2})
                                          \qquad(\alpha\equiv0). \label{eq:zexp}
\end{align}
\end{subequations}
In \eqref{eq:zexp} we require in addition that
$\alpha(p)=-\partial_e^2\mu_{q_*}(e_*(p),p)$ vanish for every $p$.
If $w_\varepsilon^s\ge0$ everywhere for both species along the
branch, then $\alpha\equiv0$ necessarily.

Let $F|\varepsilon|^\kappa$ be the first nonzero term displayed in
\eqref{eq:linearzero} or \eqref{eq:zexp}. If $F\br<0$, there is a
purely growing mode with
\[
 \lambda_\varepsilon=|\varepsilon|^{\kappa/2}\sqrt{-F/\br}
                     +o(|\varepsilon|^{\kappa/2}).
\]
In particular, if $W(v)\ge0$ for \emph{all} $v\in\R^2$ at $q_*$
and $\alpha\not\equiv0$, then the wave is unstable in both VM and
RVM, with $\lambda_\varepsilon\sim
|\varepsilon|^{3/4}\sqrt{-D_{3/2,l}/\br}$. In this case $l_2\ne0$
and the energy derivative changes sign on the wave.

\smallskip
\noindent\textup{(iii)} \emph{Uniform vanishing near $v_1=0$ for
the homogeneous states and the waves.}
For $q$ near $q_*$ let $\mathcal R_q$ be the union of the ranges
of $(e^s,p^s)$ in \eqref{eq:introinv} for both species, at $Z=0$
and on the small waves with profile $\mu_q$. Assume that for
all such $q$ the same compact set $\mathcal K$ and number $r_->0$ give
\begin{equation}
 \supp(w_q|_{\mathcal R_q})\subset\mathcal K\subset\{e>e_*(p)\},
 \qquad \inf_{\mathcal K} r(e,p)\ge r_->0 .
 \label{eq:passgap}
\end{equation}
For small $|\varepsilon|$, \eqref{eq:agcoupled} and the estimate
following it give
\[
 W_q(v)=w_\varepsilon^s(x,v)=0
 \qquad (|v_1|<r_-/\sqrt2,\ \text{all }x,\ s=\pm1).
\]
The distributions can be nonzero there. No sign is required of the
derivatives away from this region. Then
\begin{equation}
 S_{\rm c}(0,\varepsilon)=\crr \varepsilon^2+O(\varepsilon^4).
 \label{eq:thmstaticgap}
\end{equation}
If $\br\ne0$, the even dispersion relations in $\nu=\lambda^2$
have unique roots near zero for the wave and the homogeneous state
at the same $(q,P)$, respectively,
\begin{subequations}
\begin{align}
 \nu_{\rm B}(\varepsilon)&=-\crr \varepsilon^2/\br+O(\varepsilon^4), \label{eq:rootB}\\
 \nu_{\rm H}(q,k)&=\chi\delta/\br+O(\delta^2). \label{eq:rootH}
\end{align}
\end{subequations}
If $\crr/\br<0$, there is a purely growing mode with
$\lambda_\varepsilon=|\varepsilon|\sqrt{-\crr/\br}+O(|\varepsilon|^3)$. If $\crr/\br>0$, the
corresponding pair of eigenvalues is purely imaginary.
Other modes can still be unstable.

\smallskip
\noindent\emph{Stability and instability in (i)--(iii).}
Assume additionally $K_{\rm o}<K$. 
Denote the first nonzero coefficient in the applicable expansion of $S_{\rm c}(0,\varepsilon)$ above by $F$ (when it exists).
\begin{enumerate}[label=\textup{(\alph*)},leftmargin=*,itemsep=4pt]
\item If $F<0$, there is a purely growing mode, with no sign condition
on the energy derivatives.
\item Suppose the energy derivatives satisfy
\begin{equation}
 w_\varepsilon^s(x,v)=-\partial_e\mu_{q(\varepsilon)}(e^s,p^s)\ge0
 \qquad\text{for all }(x,v)\text{ and }s=\pm1 .
 \label{eq:waveweight}
\end{equation}
This is a condition on the nonconstant wave, including trapped and
free particles. Spectral stability on $\mathcal X_d$ is equivalent
to $S_{\rm c}(0,\varepsilon)\ge0$. In particular $F>0$ gives
stability for all sufficiently small nonzero amplitudes. At an exact
zero of $S_{\rm c}(0,\varepsilon)$ the wave is also spectrally stable
and has an additional even static solution.
\end{enumerate}
\end{theorem}

\begin{remark}\label{rem:vanish}
The coefficients in the stability/instability criterion above can be computed explicitly from the homogeneous equilibrium and the parameter dependence of the particle density distribution at the bifurcation point, and no further information of the inhomogeneous equilibria is needed. 
If all coefficients in the applicable expansions in Theorem~\ref{th:main} vanish, a higher-order calculation or a direct estimate of $S_{\rm c}(0,\varepsilon)$ is needed to determine its sign. Moreover, similar results can be deduced for small purely electric and magnetic equilibria with minor modifications of the proof.
\end{remark}




\subsection{Previous results}\label{sec:lit}
The role of particle trapping in electrostatic waves is discussed in \cite{BGK,ONeil,Danielson}. The work of Weibel and Fried \cite{Weibel,Fried} on anisotropy and that of Guo and Strauss \cite{GSmagnetic} on magnetic instability
motivate retaining the transverse current. In the simulations of Davidson et al.~\cite{Davidson}, the trapping frequency at saturation was comparable to the growth rate. See also \cite{BD,Ghizzo} for the role of the transverse momentum distribution.

Penrose \cite{Penrose} studied instability of homogeneous plasmas mode by mode. Guo and Strauss \cite{GSperiodic} proved instability of small BGK waves near unstable homogeneous states. Lin
\cite{LinDouble} discussed the dependence of instability on the perturbation period. Lin and Zeng \cite{LZ} constructed waves near general homogeneous distributions
in low regularity. For smooth profiles, Bian, Grenier, Huang and Pausader \cite[version 3, Lemma~1.1]{BGHP} identify the limiting cosine for small electrostatic waves. 

Guo and Lin \cite{GL} constructed stable BGK waves for distributions flat near the trapping energy. Under the related condition \eqref{eq:passgap}, the two fields in our problem enter the same orbit integral through $l_2\hat v_2-l_1$. The authors of \cite{BGHP} study the derivative at the trapping energy and the zeros of the homogeneous dielectric function for a fixed ion background. Here the dependence on $p$ of both $e_*(p)$ and the force produces the two moments in \eqref{eq:IJ}. For embedded eigenvalues and damping in kinetic models see \cite{HM,Weder}. In part (iii) the frequency bound holds on $\supp w_\varepsilon^s$, so imaginary eigenvalues may still lie in
the continuous spectrum of free transport. We make no claim of decay.

For periodic RVM, Lin and Strauss \cite{LS,sharp} related the growing modes to a self-adjoint spatial operator under a strict sign condition on the energy derivative \cite[condition (13), Theorems~2.1--2.2]{sharp}.
See also \cite{LSnonlinear} for the nonlinear problem.
Lin \cite[condition (3.3), Theorem~3.1]{LinHam} obtained a
Hamiltonian decomposition for periodic VM in a space weighted by the reciprocal of the absolute energy derivative. Here we allow that derivative to vanish on open sets and test spectral stability in $\mathcal X_d$.

Ben-Artzi \cite{BA,BAgeneral} treated nonmonotone RVM equilibria by tracking the number of negative eigenvalues. The periodic criteria in \cite[Theorems~1 and~2]{BAgeneral} impose additional kernel and mean conditions. Ben-Artzi and Holding \cite{BAHolding} studied unbounded domains. We use the periodic characteristic formulas of \cite{sharp,BAgeneral}, retain both potentials, and
count negative eigenvalues on the odd cosine harmonics after solving for the higher modes. This yields \eqref{eq:generalindex} without inverting a single potential equation. The estimates \eqref{eq:jointlimit} and \eqref{eq:fullblocks} control the reduction as the wave amplitude and the growth rate tend to zero together.

\subsection{Organization of the paper}
In Section~\ref{sec:proofsign}, we derive the field equations, justify the reduction of spectral stability and instability to the scalar $S_{\rm c} (0, \varepsilon)$ and prove Proposition~\ref{pr:cosinesign}. In Sections~\ref{sec:inner}--\ref{sec:gapcase}, we compute the leading terms (of the small amplitude $\varepsilon$) of $S_{\rm c} (0, \varepsilon)$ and prove Theorem~\ref{th:main}(i)--(iii), respectively. 
The \hyperref[app:stationary]{appendix} proves Proposition~\ref{pr:smallwaves}, which is used in Proposition~\ref{pr:branch}.


\subsection*{Disclosure of AI assistance}

During the preparation of this manuscript, the author provided the mathematical intuition and strategic directions of the perturbative analysis of spectral criterion around homogeneous equilibria and isolate the contributions of various particle orbits. OpenAI’s GPT-6.3 Astra is used to assist with carrying out auxiliary calculations.

\section{A stability criterion}\label{sec:proofsign}


In this section, we derive the (linearized) field equations, reduce spectral stability and instability to $S_{\rm c}$ and prove Proposition~\ref{pr:cosinesign}.

\subsection{The field equations}\label{sec:resolvent}
We use the characteristic averages of Lin and Strauss
\cite{LS,sharp} on the full space $\mathcal V =H_{P,0}^1\oplus H_P^1\oplus\mathbb C$ of
Section~\ref{sec:introtheorem}. For $X=(\phi,\psi,b)$ and
$Y=(\widetilde\phi,\widetilde\psi,\widetilde b)$ in $\mathcal V$, let
\[
 \begin{gathered}
 w^s=w_\varepsilon^s=-\mu_e^s,\qquad H_X=\hat v_2\psi+\hat v_1 b-\phi,\\
 (M_Z,V_Z,J_Z)=\sum_s\int_{\R^2}(w^s,\hat v_2 w^s,\hat v_2\mu_p^s)\dd v .
 \end{gathered}
\]
For $\Rea\lambda>0$, integration of \eqref{eq:linearized} along
characteristics as in \cite[\S2, (26)--(28)]{sharp} gives
\begin{equation}
 \begin{aligned}
 E_1&=-\phi_x-\lambda b,\qquad E_2=-\lambda\psi,\qquad B=\psi_x,\\
 f_\lambda^s[X]&=s\mu_p^s\psi+s w^s U^s,\qquad
 U^s=-\phi-\mathcal Q_s^\lambda H_X .
 \end{aligned}
 \label{eq:recon}
\end{equation}
Indeed $(\lambda+D^s)U^s=\hat v_1E_1+\hat v_2E_2$.
Integration by parts in $v_2$ gives
$\sum_s\int\mu_p^s\dd v=V_Z$. By parity in $v_1$,
\begin{equation}
 \rho=V_Z\psi+\sum_s\int w^s U^s\dd v,\qquad
 (j_1,j_2)=(0,J_Z\psi)+\sum_s\int w^s\hat v U^s\dd v .
 \label{eq:Gauss}
\end{equation}
Pairing the two Maxwell equations as in \eqref{eq:commonresidual}
and testing the mean longitudinal equation against $\widetilde b$
gives the form
\begin{equation}
 \begin{aligned}
 \TT_\varepsilon^\lambda[X,Y]={}&
  (\psi_x,\widetilde\psi_x)-(\phi_x,\widetilde\phi_x)
   +\lambda^2\big[(\psi,\widetilde\psi)+b\overline{\widetilde b}\big]\\
 &+\av{-M_Z\phi\overline{\widetilde\phi}
     +V_Z(\psi\overline{\widetilde\phi}+\phi\overline{\widetilde\psi})
     -J_Z\psi\overline{\widetilde\psi}}\\
 &+\sum_s\int w^s(\mathcal Q_s^\lambda H_X)\overline{H_Y}\dd\Gamma_0 .
 \end{aligned}
 \label{eq:weak}
\end{equation}
More precisely, at $f=f_\lambda[X]$ the right hand side equals
\[
 -(\partial_x E_1-\rho,\widetilde\phi)
 -(\lambda E_2+\partial_x B+j_2,\widetilde\psi)
 -\av{\lambda E_1+j_1}\overline{\widetilde b}.
\]
Since $\lambda\rho+\partial_x j_1=0$, we have $\av\rho=0$.
Testing against mean-zero $\widetilde\phi$ recovers Gauss's law,
so $\lambda E_1+j_1$ is constant and the last test sets it to zero.
Thus \eqref{eq:linearized} is equivalent to
$\TT_\varepsilon^\lambda[X,Y]=0$ for all $Y\in\mathcal V$.
A field solution gives $f^s\in L_d^2$ by \eqref{eq:recon} and
compact momentum support. Equations \eqref{eq:linearized} then give
$D^sf^s\in L_d^2$ and $E_2,B\in H_P^1$.
Identifying $(\phi,\psi)\in\mathcal X$ with $(\phi,\psi,0)$, we have
\[
 \TT_\varepsilon^\lambda[X,Y]=(R_2(X),Y_2)-(R_1(X),Y_1)
 \qquad (X,Y\in\mathcal X).
\]

\lead{Spectrum in the open right half-plane}
We show that every spectral point with $\Rea\lambda>0$ is an eigenvalue.
On $\mathcal X_d$ use coordinates $(f,a,E_2,B)$ with
\[
 \av{\rho(f)}=\av B=0,\qquad E_1=a+\partial_x^{-1}\rho(f),
 \qquad a=\av{E_1},
\]
where the primitive has mean zero. The moment maps into $L_P^2$
are bounded since $d>3$. On the domain in Section~\ref{sec:introtheorem}
consider the triangular operator
\[
 \mathcal T(f,a,E_2,B)
  =\big((-D^s f^s)_s,-\av{j_1(f)},-\partial_x B-j_2(f),-\partial_x E_2\big).
\]
For $c>1+\|\phi^0\|_\infty$ the invariant weight $(1+R(c+e^s)^2)^d$ is equivalent to $\langle v\rangle^{2d}$. The transport operator is unitary in this norm and preserves the integral of each species. Integration along the flow and testing against smooth functions give $-D^s$ with the stated distributional domain. For $\Rea\lambda>0$ we invert $\lambda-\mathcal T$ by solving first the transport equations and then the mean and free Maxwell equations. The latter block on $(E_2,B)$ is skew-adjoint with periodic boundary conditions.

The force in \eqref{eq:generator} has zero divergence in $v$ since
$\partial_{v_1}\hat v_2=\partial_{v_2}\hat v_1$. Thus for
$(\tilde f,\tilde E_1,\tilde E_2,\tilde B)
=\mathcal G_\varepsilon(f,E_1,E_2,B)$ we have
\[
 \rho(\tilde f)=-\partial_x j_1(f)=\partial_x\tilde E_1,\qquad
 \av{\tilde B}=0 .
\]
In the chosen coordinates only the force acting on $f^{0,s}$
contributes to $\mathcal G_\varepsilon-\mathcal T$.
The graph norm of $\mathcal T$ controls $E_1,E_2,B$ in $H_P^1$.
Hence the difference is compact in the graph norm by
$H_P^1\Subset L_P^2$ and compact momentum support. The Fredholm
alternative applied to
\[
 \lambda-\mathcal G_\varepsilon
 =\big[I-(\mathcal G_\varepsilon-\mathcal T)
               (\lambda-\mathcal T)^{-1}\big](\lambda-\mathcal T)
\]
proves the claim. A mode with zero fields vanishes since
$\lambda+D^s$ is invertible.

\lead{The limits at zero and infinity}
For fixed $\varepsilon$, the spectral theorem for $iD^s$ on
$L^2_{|w^s|}$ gives, for real $\lambda>0$,
\[
 \|\mathcal Q_s^\lambda\|\le1,\qquad
 \mathcal Q_s^\lambda\longrightarrow
 \begin{cases}\mathcal P^s&(\lambda\downarrow0),\\
 I&(\lambda\to\infty)
 \end{cases}
 \quad\text{strongly}.
\]
Since $X\mapsto H_X$ is compact from $\mathcal V$ into
$L^2_{|w^s|}$, the orbit term in \eqref{eq:weak} converges in
form norm at both ends. At $\lambda=0$ we take
$\mathcal Q_s^0=\mathcal P^s$. Invariance of $\sgn w^s$ and
orthogonality of $\mathcal P^s$ give
\begin{equation}
 \int w^s(\mathcal P^sH_X)\overline{H_Y}\dd\Gamma_0
 =\int w^s(\mathcal P^sH_X)\overline{\mathcal P^sH_Y}\dd\Gamma_0 .
 \label{eq:projpair}
\end{equation}

\subsection{Reduction to the first cosine}\label{sec:reduction}
Let $\Phi_s^t$ be the flow of $D^s$. For fixed $p=p^s$, the critical
values of $e_*(p-s\psi^0(y))+s\phi^0(y)$ form a null set by Sard's
theorem. Since $\det\partial_v(e^s,p^s)=\hat v_1\ne0$ off $v_1=0$,
Fubini's theorem gives regular levels almost everywhere. Each connected
component of a regular level at fixed $p$ is compact and hence a
periodic orbit. On such an orbit $\mathcal O$ of period $T_{\mathcal O}$ put
\[
 \omega_{\mathcal O}=\frac{2\pi}{T_{\mathcal O}},\quad
 H_{X,n}(x,v)=\frac1{T_{\mathcal O}}\int_0^{T_{\mathcal O}}
 H_X(\Phi_s^t(x,v))e^{-in\omega_{\mathcal O}t}\dd t,\quad
 H_{X,0}=\mathcal P^s H_X .
\]
For $X,Y\in\mathcal X$, reflection in $v_1$ reverses the flow and
preserves $w^s,H_X,H_Y$. Thus we may average the two time directions
in \eqref{eq:introQ}. Invariance of $w^s\dd\Gamma_0$ and Parseval's
identity on each orbit give, for real $\lambda\ge0$,
\begin{equation}
 \begin{gathered}
 \int w^s(\mathcal Q_s^\lambda H_X)\overline{H_Y}\dd\Gamma_0
    =\int w^s\sum_{n\in\mathbb Z}m_n H_{X,n}\overline{H_{Y,n}}
                                      \dd\Gamma_0 , \\
m_0=1,\qquad
 m_n=\Rea\frac{\lambda}{\lambda+in\omega_{\mathcal O}}
       =\frac{\lambda^2}{\lambda^2+n^2\omega_{\mathcal O}^2}
       \quad(n\ne0),\\                                
 \end{gathered}
 \label{eq:orbitseries}
\end{equation}
Thus $\TT_\varepsilon^\lambda$ is Hermitian on $\mathcal X$ even for $w^s$ with changing sign \cite[Lemmas~3.4--3.5]{BAgeneral}.

\lead{Uniform estimates}
We use the variable $y=kx$. Let $\TT_0^0$ be the static form at $(q_*,k_0,0)$. For small $|\varepsilon|$ and small real $\lambda\ge0$ we claim
\begin{align}
 \|\TT_\varepsilon^0-\TT_0^0\|_{\mathcal V\to\mathcal V^*}
    &\le C\sqrt{|\varepsilon|}, \label{eq:staticlimit}\\
 \|\TT_\varepsilon^\lambda-\TT_0^0\|_{\mathcal X\to\mathcal X^*}
    &\le C(\sqrt{|\varepsilon|}+\lambda). \label{eq:jointlimit}
\end{align}
By species symmetry and \eqref{eq:branch}, the local terms differ by
$O(\varepsilon^2+\lambda^2)$. On the common compact momentum support,
\eqref{eq:introinv} gives
\[
 \operatorname{osc}_{\mathcal O}v_1^2+
 \operatorname{osc}_{\mathcal O}\hat v_2\le C|\varepsilon|,
 \qquad \operatorname{osc}_{\mathcal O}\hat v_1\le C\sqrt{|\varepsilon|},
\]
where, for a real-valued function $g$ on $\mathcal O$,
\[
 \operatorname{osc}_{\mathcal O}g
 :=\sup_{z,z'\in\mathcal O}|g(z)-g(z')|
 =\sup_{\mathcal O}g-\inf_{\mathcal O}g .
\]
For $|v_1|>C_0\sqrt{|\varepsilon|}$ with $C_0$
large the orbit passes and $|v_1|$ stays comparable to its initial
value. Its time density $\xi=1/|\hat v_1|$ satisfies
\[
 \|\xi/\av\xi-1\|_\infty\le C|\varepsilon|/v_1^2,\qquad
 \omega_{\mathcal O}=k/\av\xi\ge c_0|v_1|.
\]
For $\av f=\av g=0$, fix any value $a$ of $\hat v_2$ on this orbit.
Then
\[
 \mathcal P^s(\hat v_2 f-g)=
 \av{(\xi/\av\xi-1)(af-g)}
 +\av{(\xi/\av\xi)(\hat v_2-a)f}.
\]
Using $H^1(\T)\hookrightarrow L^\infty(\T)$ and the supremum
bound on the remaining orbits gives, in both regions,
\begin{equation}
 |\mathcal P^s(\hat v_2 f-g)|
 \le C\frac{|\varepsilon|}{v_1^2+|\varepsilon|}
            (\|f\|_{H^1}+\|g\|_{H^1}) .
 \label{eq:meanbound}
\end{equation}
The fraction has integral $O(\sqrt{|\varepsilon|})$ in $v_1$.
For $X\in\mathcal V$, let $c=\av\psi$. Apply \eqref{eq:meanbound} with $f=\psi-c$, $g=\phi$ and use
\[
 \mathcal P^s(c\hat v_2+b\hat v_1)
 =c\hat v_2+b\hat v_1+O(\sqrt{|\varepsilon|})(|c|+|b|).
\]
In the homogeneous case, the projection of $H_X$ is $c\hat v_2+b\hat v_1$ almost everywhere. Thus \eqref{eq:projpair} and $w^s=W+O(|\varepsilon|)$ give \eqref{eq:staticlimit}.

For $X\in\mathcal X$, \eqref{eq:orbitseries}, Parseval's identity and the frequency bound above give
\[
 \sum_s\int |w^s|\sum_{n\ne0}m_n|H_{X,n}|^2\dd\Gamma_0
 \le C\|X\|_{\mathcal X}^2
 \left(\sqrt{|\varepsilon|}+
 \int_{\R}\min(1,\lambda^2/v_1^2)\dd v_1\right).
\]
The first term bounds the contribution from $|v_1|\le C_0\sqrt{|\varepsilon|}$. The integral is $4\lambda$,
so polarization proves \eqref{eq:jointlimit}.

\lead{The equation on $\mathcal Y_l$}
We decompose $\mathcal X=\mathbb C X_0\oplus\mathcal Y_l$, where $X_0$ and $\mathcal Y_l$ are defined in \eqref{eq:introY}. For $t=\TT_\varepsilon^\lambda$, let
\[
 (B Y)[V]=t[Y,V],\qquad r[V]=t[X_0,V],\qquad \ell_1[Y]=t[Y,X_0]
 \quad (Y,V\in\mathcal Y_l).
\]
At the critical homogeneous state and $\lambda=0$ the orbit mean of every odd cosine vanishes for $v_1\ne0$. Thus the $n$th block is
\[
 T_n=G_0(n^2K I-DF_{q_*}(0))
     =\begin{pmatrix}-n^2K-M&V\\V&n^2K-J\end{pmatrix},\qquad T_1l=0.
\]
Only component $h=3-j$ of the first cosine remains in $\mathcal Y_l$. Since $K\ne K_{\rm o}$ and $\ell\cdot l=1$, the spectral projection of $DF_{q_*}(0)$ at $K$ is $l\ell^{\mathsf T}$. Hence
\[
 K I-DF_{q_*}(0)=(K-K_{\rm o})(I-l\ell^{\mathsf T}).
\]
Substituting $\ell=\sigma_l G_0l/\chi$ and using $l_j=1$ gives
\begin{equation}
 T_1=-\frac{\sigma_l(K-K_{\rm o})}{\chi}
 \begin{pmatrix}l_2^2&-l_1l_2\\-l_1l_2&l_1^2\end{pmatrix},
 \qquad
 (T_1)_{hh}=-\frac{\sigma_l(K-K_{\rm o})}{\chi}\ne0 .
 \label{eq:complemententry}
\end{equation}
For odd $n\ge3$, Assumption~\ref{ass:first} gives invertibility and $\|T_n^{-1}\|\le Cn^{-2}$. Thus
$B(0,0)^{-1}:\mathcal Y_l^*\to\mathcal Y_l$ is bounded.
By \eqref{eq:jointlimit} a Neumann series gives
$\|B(\lambda,\varepsilon)^{-1}\|\le2\|B(0,0)^{-1}\|$.
Writing $X=X_0+Y$, equation \eqref{eq:commonresidual} gives
\begin{equation}
 \begin{aligned}
 BY&=-r,\qquad
 S_{\rm c}=\sigma_l\,t[X,X_0]
  =\sigma_l\{t[X_0,X_0]-\ell_1[B^{-1}r]\},\\
 |\ell_1[B^{-1}r]|&\le\|\ell_1\|\|B^{-1}\|\|r\|.
 \end{aligned}
 \label{eq:fullblocks}
\end{equation}
Here $\ell_1[Y]=\overline{r[Y]}$ for real $\lambda\ge0$.
If $t[U,V]=0$ for all $V\in\mathcal Y_l$, then
$U-(U_j,\Cmode)X\in\ker B=\{0\}$. Testing against $X_0$ now
gives a nontrivial kernel on $\mathcal X$ precisely when
$S_{\rm c}=0$. For $\lambda>0$, symmetry and \eqref{eq:recon}
then give a purely growing mode.

\subsection{The stability criterion}\label{sec:signproof}
\begin{proof}[Proof of Proposition~\ref{pr:cosinesign}]
\emph{The first cosine and sine.}
Let $X_{\rm c}=(\phi_{\rm c},\psi_{\rm c},0)$ be the solution
of \eqref{eq:commonresidual} at $\lambda=0$. For $Y\in\mathcal X$,
$Y-(Y_j,\Cmode)X_0\in\mathcal Y_l$.
The half-period shift and reflection described in
Section~\ref{sec:introtheorem} separate $\mathcal X$ from the
other symmetry classes. Thus
\begin{equation}
 \TT_\varepsilon^0[X_{\rm c},Y]
   =\sigma_l S_{\rm c}(0,\varepsilon)(\Cmode,Y_j)
                      \qquad (Y\in\mathcal V).
 \label{eq:cosidentity}
\end{equation}
Denote $\mathcal S=\sqrt2\sin y$. Since
$(\partial_y (Z_\varepsilon)_j,\mathcal S)=-\varepsilon/\sqrt2+
O(|\varepsilon|^3)$, the normalized translation
\begin{equation}
 X_{\rm s}=(\phi_{\rm s},\psi_{\rm s},0)
 =\frac{(\partial_y Z_\varepsilon,0)}
        {(\partial_y (Z_\varepsilon)_j,\mathcal S)},\qquad
 \TT_\varepsilon^0[X_{\rm s},Y]=0\qquad(Y\in\mathcal V)
 \label{eq:sinidentity}
\end{equation}
is well defined. Indeed, differentiate \eqref{eq:introstat} and use
$\hat v_2\partial_y\psi^0-\partial_y\phi^0=(s/k)D^s v_1$,
whose orbit average vanishes. Thus $S_{\rm c}(0,\varepsilon)=0$
gives an even static solution independent of translation for either
ordering of $K$ and $K_{\rm o}$.

\lead{Part \textup{(a)}}
Let $K_{\rm o}<K$ and $S_{\rm c}(0,\varepsilon)<0$.
We compare negative eigenvalue counts for real $\lambda\ge0$
as in \cite{BA,BAgeneral}. On $\mathcal X$, denote the operator
$t=\TT_\varepsilon^\lambda=\mathfrak p+\mathfrak r$, where
\[
 \mathfrak p[X,X]=-k^2\|\phi_y\|^2+k^2\|\psi_y\|^2+\lambda^2\|\psi\|^2,
 \qquad |\mathfrak r[X,Y]|\le C\|X\|_{L^2}\|Y\|_{L^2}.
\]
The bound follows from $\|\mathcal Q_s^\lambda\|\le1$.
Split the odd cosines into $L=\{1,3,\ldots,2m-1\}$ and the
remaining indices $H$. Identifying \(\mathcal X_H\) with its dual through the $\|\cdot\|_{\dot{H}^1}$ inner product,
\[
 \|\mathfrak p_{HH}^{-1}\|\le k^{-2},\qquad
 \|\mathfrak r_{HH}\|\le C(2m+1)^{-2}<k^2/2
\]
for fixed large $m$. Thus the corresponding operator $t_{HH}$ is uniformly invertible and
\[
 D_m(\lambda)=t_{LL}-t_{LH}t_{HH}^{-1}t_{HL},\qquad
 x\in\ker D_m(\lambda)\ \Longleftrightarrow\
 (x,-t_{HH}^{-1}t_{HL}x)\in\ker t .
\]
By \eqref{eq:orbitseries} this matrix is Hermitian, and by
Section~\ref{sec:resolvent} it is continuous down to zero. Let $n^-$ be the number of negative eigenvalues with multiplicity. We claim
\begin{equation}
 n^-(D_m(0))=m+\sigma_l,\qquad
 n^-(D_m(\Lambda))=m\quad\text{for all sufficiently large }\Lambda .
 \label{eq:generalindex}
\end{equation}

At $(\lambda,\varepsilon)=(0,0)$ the blocks are independent.
On the retained part of $\mathcal Y_l$ the first entry has sign
$-\sigma_l$ by \eqref{eq:complemententry}. For $n\in L$, $n\ge3$,
\[
 \det T_n=-(n^2K-K)(n^2K-K_{\rm o})<0 .
\]
Hence the restriction has $m-1+\mathbf1_{\{\sigma_l=1\}}$
negative eigenvalues and no kernel. This persists at $\lambda=0$
for small waves by \eqref{eq:jointlimit}. Let $x$ be the retained
part of $X_{\rm c}$. Eliminating the higher harmonics in
\eqref{eq:cosidentity} gives, for $(z_j,\Cmode)=0$,
\[
 (D_m(0)(\tau x+z),\tau x+z)
   =\sigma_l S_{\rm c}(0,\varepsilon)|\tau|^2+(D_m(0)z,z).
\]
The remaining sign is also $-\sigma_l$, proving the first count.

For the second count fix $\varepsilon$. The $M_Z,V_Z$ terms
in \eqref{eq:weak} give the cancellation
\[
 \mathfrak r[(\phi,0),Y]=-\sum_s\int w^s
   \big[(\mathcal Q_s^\lambda-I)\phi\big]\overline{H_Y}\dd\Gamma_0
 =o(1)\|\phi\|_{H^1}\|Y\|_{\mathcal X}
 \quad(\lambda\to\infty)
\]
by the form convergence in Section~\ref{sec:resolvent}.
Since $\mathfrak p_{LH}=0$ and $t_{HH}^{-1}$ is uniformly bounded,
the diagonal blocks of $D_m(\lambda)$ satisfy
\[
 \begin{aligned}
 (D_m(\lambda)(\phi,0),(\phi,0))&=-k^2\|\phi_y\|^2+o(1)\|\phi\|_{H^1}^2,\\
 (D_m(\lambda)(0,\psi),(0,\psi))&=\lambda^2\|\psi\|^2+O_m(1)\|\psi\|^2 .
 \end{aligned}
\]
These give negative and positive subspaces of dimension $m$ each.
Both endpoints in \eqref{eq:generalindex} are invertible. The
change in count gives a kernel for some $0<\lambda<\Lambda$,
hence a purely growing mode by \eqref{eq:recon}.

\lead{Part \textup{(b)}}
Assume $K_{\rm o}<K$, $w^s\ge0$ and $S_{\rm c}(0,\varepsilon)\ge0$. Since
$Z_\varepsilon(\pi/2)=0$, we have $W_q\ge0$, $M(q)\ge0$ and
$K+M=K+M(q)+O(\varepsilon^2)>0$. Comparing the first diagonal
entry of $T_1$ with \eqref{eq:complemententry} yields
\[
 0<K+M=-(T_1)_{11}
      =\frac{\sigma_l(K-K_{\rm o})}{\chi}l_2^2 .
\]
Since $K>K_{\rm o}$, we have $\sigma_l=1$. Our normalization
then gives $j=2$, $l_2=1$ and $\chi=1-l_1^2$.
Suppose a mode has $\Rea\lambda>0$. By \eqref{eq:recon} and
$\mathcal P^s\mathcal Q_s^\lambda=\mathcal P^s$,
\begin{equation}
 (\lambda+D^s)U^s=\hat v_1 E_1+\hat v_2 E_2,\qquad
 \mathcal P^s(U^s+\hat v_2\psi+\hat v_1 b)=0 .
 \label{eq:modeU}
\end{equation}
Write $\|\cdot\|_s=\|\cdot\|_{L^2_{w^s}}$. Pair the first equation
with $U^s$ and take real parts. Skew-adjointness, \eqref{eq:Gauss}
and Maxwell's equations yield
\[
 \begin{aligned}
 (\Rea\lambda)\sum_s\|U^s\|_s^2
 &=\Rea\{(E_1,j_1)+(E_2,j_2)-(E_2,J_Z\psi)\}\\
 &=-(\Rea\lambda)\left(\|E_1\|^2+\|E_2\|^2+\|B\|^2
                                 -\av{J_Z|\psi|^2}\right).
 \end{aligned}
\]
Since $\Rea\lambda>0$, the mode has zero energy,
\begin{equation}\label{eq:modeenergy}
 0=\mathcal E=|\lambda|^2\|\psi\|^2+\|\psi_x\|^2-\av{J_Z|\psi|^2}
                +\|E_1\|^2+\sum_s\|U^s\|_s^2 .
\end{equation}
\lead{A trial potential}
For any $\xi\in H^1_{P,0}$ put $X_\xi=(\xi,\psi,b)$. By
\eqref{eq:modeU}, Gauss's law and \eqref{eq:Gauss},
\[
 \begin{aligned}
 \mathcal P^s(U^s+\xi)&=-\mathcal P^s H_{X_\xi},\\
 2\Rea(E_1,\xi_x)&=-2\Rea\left((V_Z\psi,\xi)
          +\sum_s\int w^s U^s\bar\xi\dd\Gamma_0\right).
 \end{aligned}
\]
Expand the squares, using orthogonality of $\mathcal P^s$ in
$L^2_{w^s}$. The mixed terms cancel and \eqref{eq:modeenergy} becomes
\begin{equation}
 \boxed{\begin{aligned}
 0=\mathcal E={}&|\lambda|^2\|\psi\|^2+\TT_\varepsilon^0[X_\xi,X_\xi]
                       +\|E_1+\xi_x\|^2\\
             &+\sum_s\|(I-\mathcal P^s)(U^s+\xi)\|_s^2 .
 \end{aligned}}
 \label{eq:squares}
\end{equation}
We can choose $\xi$ independently of the mode potential $\phi$. Denote
\[
 a=(\psi,\Cmode),\quad d_{\rm s}=(\psi,\mathcal S),\quad
 c=\av\psi,\quad h=\psi-a\psi_{\rm c}-d_{\rm s}\psi_{\rm s}-c .
\]
Parity and normalization give $h\perp 1,\Cmode,\mathcal S$.
Choose
\begin{equation}
 \begin{aligned}
 \xi&=a\phi_{\rm c}+d_{\rm s}\phi_{\rm s}+l_1 h,\qquad Y=(l_1h,c+h,b),\\
 X_\xi&=aX_{\rm c}+d_{\rm s}X_{\rm s}+Y .
 \end{aligned}
 \label{eq:trial}
\end{equation}
Then $\av\xi=0$. By \eqref{eq:cosidentity} and \eqref{eq:sinidentity},
\begin{equation}
 \TT_\varepsilon^0[X_\xi,X_\xi]
 =S_{\rm c}(0,\varepsilon)|a|^2+\TT_\varepsilon^0[Y,Y].
 \label{eq:split}
\end{equation}

\lead{Higher harmonics and spatial means}
At the critical homogeneous state $\mathcal P^s H_Y=\hat v_2 c+\hat v_1 b$
almost everywhere. Expanding $l^{\mathsf T} T_1 l=0$ with $l_2=1$
gives $-M l_1^2+2V l_1-J=-K\chi$. Hence
\begin{equation}
 \begin{aligned}
 \TT_0^0[Y,Y]&=\chi K(\|h_y\|^2-\|h\|^2)+\kappa_2|c|^2+\kappa_1|b|^2,\\
 \kappa_i&=2\int_{\R^2}\mu_{q_*}(T(v),v_2)\partial_{v_i}\hat v_i\dd v>0 .
 \end{aligned}
 \label{eq:criticalgap}
\end{equation}
Indeed, writing $W(v)=w_{q_*}(T(v),v_2)$, integration by parts gives
$\kappa_2=-J+2\int W\hat v_2^2\dd v$ and
$\kappa_1=2\int W\hat v_1^2\dd v$. For both velocity laws, $\partial_{v_i}\hat v_i>0$, and $K>0$ excludes a zero distribution.

Since $h\perp 1,\Cmode,\mathcal S$, we have
$\|h_y\|^2\ge4\|h\|^2$. The lower bound in \eqref{eq:criticalgap}
therefore persists by \eqref{eq:staticlimit}. For some $c_0>0$,
\begin{equation}
 \TT_\varepsilon^0[Y,Y]\ge
 c_0(\|h\|_{H^1}^2+|c|^2+|b|^2).
 \label{eq:trialgap}
\end{equation}
It follows from \eqref{eq:squares} and \eqref{eq:split} that
\[
 0\ge|\lambda|^2\|\psi\|^2+S_{\rm c}(0,\varepsilon)|a|^2
       +c_0(\|h\|_{H^1}^2+|c|^2+|b|^2)\ge0 .
\]
If $S_{\rm c}(0,\varepsilon) \ge 0$, the first term forces
$\psi=0$. Equation \eqref{eq:modeenergy} gives $E_1=0$ and
$w^sU^s=0$. Thus \eqref{eq:recon} gives $f^s=0$ and all fields vanish.
By Section~\ref{sec:resolvent}, this excludes the entire spectrum in $\Rea\lambda>0$. Part (a) proves the converse in \eqref{eq:iff}.
\end{proof}

\section{The contribution of particles near zero longitudinal momentum}\label{sec:inner}
In this section, we consider the contribution of particles near zero longitudinal momentum and prove Theorem~\ref{th:main}\textup{(i)}. 
\begin{proof}[Proof of Theorem~\ref{th:main}\textup{(i)}]
It suffices to give proof for the case $\varepsilon>0$ (apply a half-period translation if necessary). 
We keep both components of $l=(l_1,l_2)$ throughout the proof.
With the normalization of Section~\ref{sec:bif}, let
\[
 X_0=l\Cmode,\qquad b_l(v)=l_2\hat v_2-l_1,\qquad
 H_{X_0}=b_l(v)\Cmode,\qquad d=d_l(p)=|l_2U(p)-l_1|.
\]
We compute $S_{\rm c}$ at $\lambda=k\sqrt{\varepsilon}\,\gamma$
for fixed $\gamma\ge0$. The value of $S_{\rm c}$ at $\gamma=0$ will yield \eqref{eq:thmstatictrace}. The signs at two positive values of
$\gamma$ will give the asserted growth rate.

\lead{Reduction to an integral along characteristics}
The identity $T_1l=0$ in Section~\ref{sec:reduction} gives
$\TT_0^0[X_0,\cdot]=0$. The local coefficients in \eqref{eq:weak}
are even in $Z_\varepsilon$ after summing the two species. By
\eqref{eq:branch}, $|q-q_*|+|k-k_0|=O(\varepsilon^2)$, so
\[
 \TT_\varepsilon^\lambda[X_0,X_0]=\lambda^2 l_2^2+
 \sum_s\int w_\varepsilon^s H_{X_0}\mathcal Q_s^\lambda H_{X_0}
       \dd\Gamma_0+O(\varepsilon^2).
\]
Use the notation $B,r,\ell_1$ of \eqref{eq:fullblocks}. For
$0\le\gamma\le\Gamma$, \eqref{eq:jointlimit} gives
\[
 \|r\|+\|\ell_1\|\le C_\Gamma\sqrt{\varepsilon},\qquad
 \|B^{-1}\|\le C,\qquad
 |\ell_1[B^{-1}r]|+\lambda^2 l_2^2\le C_\Gamma\varepsilon .
\]
Hence \eqref{eq:fullblocks} gives
\begin{equation}
 \frac{S_{\rm c}(k\sqrt{\varepsilon}\,\gamma,\varepsilon)}
      {\sqrt{\varepsilon}}
 =\frac{\sigma_l}{\sqrt{\varepsilon}}\sum_s
   \int w_\varepsilon^s H_{X_0}\mathcal Q_s^\lambda H_{X_0}\dd\Gamma_0
   +O_\Gamma(\sqrt{\varepsilon}).
 \label{eq:orbitmain}
\end{equation}
At $\gamma=0$, \eqref{eq:projpair} gives
$\int w_\varepsilon^s|\mathcal P^s H_{X_0}|^2\dd\Gamma_0$
for each species.

\lead{The longitudinal force and the limiting trajectories}
Fix a species $s$ and the conserved transverse momentum $p=p^s$.
At $v_1=0$, $v_2=p-s\psi_\varepsilon^0$ and
$\hat v_2=U(p)-s\psi_\varepsilon^0 U'(p)+O(\varepsilon^2)$.
Here $U'=1$ in VM and $U'=(1+p^2)^{-3/2}$ in RVM.
By \eqref{eq:introinv} and \eqref{eq:introbranch},
\begin{equation}
 \begin{gathered}
 E_1^0=k\varepsilon l_1\sin y+O(k\varepsilon^3),\qquad
 B^0=-k\varepsilon l_2\sin y+O(k\varepsilon^3),\\
 s(E_1^0+\hat v_2B^0)
    =s\,k\varepsilon(l_1-l_2U(p))\sin y+O(k\varepsilon^2).
 \end{gathered}
 \label{eq:forcecoupled}
\end{equation}
The coefficient of the force in \eqref{eq:forcecoupled} also
enters the field integral in \eqref{eq:orbitmain} through
\[
 b_l(0,p)^2
 =l^{\mathsf T}\begin{pmatrix}1&-U\\-U&U^2\end{pmatrix}l
 =l_1^2-2l_1l_2U+l_2^2 U^2=d^2 .
\]

At a fixed $p=p^s$, let $\Delta_s=v_1^2-2sp\psi_\varepsilon^0+(\psi_\varepsilon^0)^2$.
The exact energy identities in VM and RVM are
\[
 e^s-e_*(p)-s\phi_\varepsilon^0
  =T(v_1,p-s\psi_\varepsilon^0)-T(0,p)
  =\begin{cases}
      \Delta_s/2,&\mathrm{VM},\\[2pt]
      \displaystyle\frac{\Delta_s}
       {\sqrt{1+p^2+\Delta_s}+\sqrt{1+p^2}},&\mathrm{RVM}.
    \end{cases}
\]
Using $U=p/m_*$ and expanding at $\Delta_s=0$ gives
\[
\begin{aligned}
 e^s-e_*&=s\phi_\varepsilon^0+\frac{\Delta_s}{2m_*}+O(\Delta_s^2)\\
 &=\frac{v_1^2}{2m_*}+s(\phi_\varepsilon^0-U\psi_\varepsilon^0)
           +O\big(v_1^4+|\psi_\varepsilon^0|v_1^2+|\psi_\varepsilon^0|^2\big).
\end{aligned}
\]
Set $v_1=\sqrt{\varepsilon}\,z$. At fixed $y$ we have
$\dd v_2=\dd p$, so
$\dd\Gamma_0=\sqrt{\varepsilon}\,\dd y\,\dd z\,\dd p/(2\pi)$.
For bounded $p,z$, the exact momentum identity and the expansion
above give
\begin{equation}
 \begin{aligned}
 v_1^2&=R(e^s-s\phi_\varepsilon^0(y))^2
                      -(p-s\psi_\varepsilon^0(y))^2,\\
 \frac{e^s-e_*(p)}{\varepsilon}
    &=\frac{z^2}{2m_*}+s(l_1-l_2U)\cos y+O(\varepsilon).
 \end{aligned}
 \label{eq:pend}
\end{equation}
For fixed $p$ with $d>0$ take $\tilde y=y$ if $s(l_2U-l_1)>0$
and $\tilde y=y+\pi$ otherwise. Then
\begin{equation}
 \begin{gathered}
 (l_2U-l_1)\Cmode(y)=s\,d\,\Cmode(\tilde y),\qquad
 v_1=\sqrt{\varepsilon m_*d}\,\tilde z,\\
 \theta=k\sqrt{\varepsilon d/m_*}\,t,\qquad
 \tau=\frac{\lambda}{k\sqrt{\varepsilon d/m_*}}
      =\gamma\sqrt{m_*/d}.
 \end{gathered}
 \label{eq:rescaledpend}
\end{equation}
Using \eqref{eq:pend} in the characteristic equations
$\dot y=k\hat v_1$, $\dot v_1=s(E_1^0+\hat v_2B^0)$, we find
\[
 \begin{aligned}
 \frac{e^s-e_*}{\varepsilon d}
 &=\frac{\tilde z^2}{2}-\cos\tilde y+O_p(\varepsilon),\\
 \frac{\dd\tilde y}{\dd\theta}
 &=\tilde z+O_p(\varepsilon),\qquad
 \frac{\dd\tilde z}{\dd\theta}=-\sin\tilde y+O_p(\varepsilon).
 \end{aligned}
\]
At this $p$ the errors are uniform for bounded $\tilde z$.
The limiting Hamiltonian is
$H_{\rm P}(\tilde y,\tilde z)=\tilde z^2/2-\cos\tilde y$.
Thus the trapping
width in $v_1$ is of order $\sqrt{\varepsilon m_*d}$, and the
frequency at the bottom of the well is asymptotic to
$k\sqrt{\varepsilon d/m_*}$.

\lead{Trapped and free particles}
On a regular orbit of energy $e=e^s$,
\[
 \mathcal P^s g=
 \frac{\displaystyle\oint g\,m(e-s\phi_\varepsilon^0)|\dd y|/|v_1|}
      {\displaystyle\oint m(e-s\phi_\varepsilon^0)|\dd y|/|v_1|}.
\]
These integrals traverse the connected orbit once, including both
legs for a trapped particle. At a regular limiting energy
$h=H_{\rm P}(\tilde y,\tilde z)$, the first line of \eqref{eq:pend}
gives, as a function of the shifted position $u$ along the orbit,
\[
 \frac{v_1(u)^2}{\varepsilon m_*d}\longrightarrow 2(h+\cos u)
 \quad\text{in }C^2 .
\]
For a passing particle the limit is strictly positive. For a trapped
particle the zeros are simple, and the substitution
$\sqrt{|u-u_{\rm turn}|}$ at each turning point removes the
square-root singularity. Thus the period and the orbit integrals
converge in the time variable $\theta$. The separatrix and stationary
points have zero phase measure.

On the limiting orbit through $(\tilde y,\tilde z)$ let
$\omega_{\rm P}=2\pi/T_{\rm P}(\tilde y,\tilde z)$ and denote the
time Fourier coefficients of $\Cmode$ by $\widehat{\Cmode}_n$.
In particular $\widehat{\Cmode}_0=(\mathcal P_{\rm pend}\Cmode)
(\tilde y,\tilde z)$ by \eqref{eq:pendaverage}.
With corresponding time origins, the convergence
of trajectories and periods gives, for each $n\in\mathbb Z$,
\begin{equation}
 \begin{aligned}
 w_\varepsilon^s&\longrightarrow w_*(p),&
 \frac{\omega_{\mathcal O}}{k\sqrt{\varepsilon d/m_*}}
      &\longrightarrow\omega_{\rm P},\\
 H_{X_0,n}&\longrightarrow s\,d\,\widehat{\Cmode}_n,&
 \mathcal P^s H_{X_0}&\longrightarrow
                 s\,d\,\mathcal P_{\rm pend}\Cmode .
 \end{aligned}
 \label{eq:observablelimit}
\end{equation}
Here $H_{X_0,n}$ is defined before \eqref{eq:orbitseries}. The sign
in the second line follows from \eqref{eq:rescaledpend}.

\lead{An estimate uniform in $p$}
The change of variables \eqref{eq:rescaledpend} degenerates at $d=0$.
Use \eqref{eq:meanbound} in $z=v_1/\sqrt{\varepsilon}$ before
changing to $\tilde z$. Uniformly on the common momentum support,
\[
 |\mathcal P^s H_{X_0}|\le C/(1+z^2),\qquad
 \omega_{\mathcal O}\ge c k\sqrt{\varepsilon}|z|
               \quad\text{for large }|z|.
\]
With the multipliers $m_n$ in \eqref{eq:orbitseries}, Parseval gives
\[
 \sum_{n\ne0}m_n |H_{X_0,n}|^2
 \le \min(1,\lambda^2/\omega_{\mathcal O}^2)\|H_{X_0}\|_\infty^2
 \le C\gamma^2/z^2 .
\]
For bounded $z$, we use $0\le m_n\le1$. At $\lambda=0$, we take $m_0=1$ and $m_n=0$ for $n\ne0$. Combining the estimate with \eqref{eq:meanbound} for the mean, we obtain
\begin{equation}
 |w_\varepsilon^s|\sum_{n\in\mathbb Z}m_n|H_{X_0,n}|^2
 \le \frac{C_\Gamma\mathbf1_{\{|p|\le C\}}}{1+z^2},
 \qquad 0\le\gamma\le\Gamma .
 \label{eq:domorbit}
\end{equation}
If $l_2\ne0$, strict monotonicity of $U$ implies that at most one
$p$ satisfies $d=0$. If $l_2=0$, then $d=1$. Thus the limit
for $d>0$ suffices in the integral over $p$.

\lead{The coefficient at $\lambda=0$}
For fixed $p$ with $d>0$, the change $z=\sqrt{m_*d}\,\tilde z$ gives
$\dd y\,\dd z/(2\pi)=\sqrt{m_*d}\,\dd\Gamma_{\rm P}$, where
$\dd\Gamma_{\rm P}=\dd\tilde y\,\dd\tilde z/(2\pi)$.
By \eqref{eq:observablelimit}--\eqref{eq:domorbit} and dominated
convergence, for each species
\[
\begin{aligned}
 &\lim_{\varepsilon\downarrow0}\frac1{\sqrt{\varepsilon}}
   \int_0^{2\pi}\!\int_{\R}
          w_\varepsilon^s|\mathcal P^s H_{X_0}|^2
          \,\dd v_1\,\frac{\dd y}{2\pi}\\
 &\qquad=
 \underbrace{w_*(p)}_{\text{value of }-\mu_e}\,\cdot\,
 \underbrace{d^2}_{\text{two field factors}}\,\cdot\,
 \underbrace{\sqrt{m_*d}}_{\text{Jacobian}}\,\cdot\,
 \underbrace{\int|\mathcal P_{\rm pend}\Cmode|^2
                    \dd\Gamma_{\rm P}}_{\CP}.
\end{aligned}
\]
Here $v_2=p-s\psi_\varepsilon^0(y)$. The same bound allows integration
in $p$. More generally, for a bounded continuous function $G$,
$G(\sqrt{\varepsilon}\,z,p)\to G(0,p)$ gives
\[
 \begin{aligned}
 &\lim_{\varepsilon\downarrow0}\frac1{\sqrt{\varepsilon}}
   \sum_s\int G(v_1,p^s)\,w_\varepsilon^s
               |\mathcal P^sH_{X_0}|^2\dd\Gamma_0\\
 &\qquad=2\CP\int_{\R}G(0,p)\,w_*(p)\sqrt{m_*}\,d_l^{5/2}\dd p .
 \end{aligned}
\]
Both species contribute equally since $|s\,d|^2=d^2$.
Choosing $G=1$ in this identity and using \eqref{eq:orbitmain}
gives
\begin{equation}
 \lim_{\varepsilon\downarrow0}
 \frac{S_{\rm c}(0,\varepsilon)}{\sqrt{\varepsilon}}
 =\CP\left[2\sigma_l\int_{\R}
     w_*(p)\sqrt{m_*}\,d_l^{5/2}\dd p\right]
 =\CP\,\IP .
 \label{eq:innerstatic}
\end{equation}

\phantomsection\label{par:Izeta}For $j=2$ we have $l=(\zeta,1)$,
$\sigma_l=1$ and $d_l=|U-\zeta|$.
Substitution of the two velocity laws \eqref{eq:law} gives
\[
 \IP_\zeta=
 \begin{cases}
 \displaystyle 2\int_{\R}w_{q_*}(p^2/2,p)\,|p-\zeta|^{5/2}\dd p,
       &\mathrm{VM},\\[5pt]
 \displaystyle 2\int_{\R} w_{q_*}(\sqrt{1+p^2},p)\,(1+p^2)^{1/4}
          \left|\frac{p}{\sqrt{1+p^2}}-\zeta\right|^{5/2}\dd p,
       &\mathrm{RVM}.
 \end{cases}
\]
In both cases $\JP_\zeta=2\int_{\R} w_*(p)m_*(p)(U(p)-\zeta)^2\dd p$.

\lead{The constant $C_{\rm P}$}
To evaluate \eqref{eq:pendaverage} for $\Cmode$, use
$\dd\theta=|\dd\tilde y|/|\tilde z|$ on each leg of the orbit.
For $h=\tilde z^2/2-\cos\tilde y$ with $h>-1$ and $h\ne1$, let 
\[
\begin{gathered}
 Y_h=\{u\in(-\pi,\pi):h+\cos u>0\},\qquad
 \dd\ell_h(u)=\frac{\dd u}{\sqrt{2(h+\cos u)}},\\
 \tilde z_\sigma=\sigma\sqrt{2(h+\cos\tilde y)},\qquad
 \left|\partial_h \tilde z_\sigma\right|=\frac1{\sqrt{2(h+\cos\tilde y)}},
 \qquad \sigma=\pm1,\\
 (\mathcal P_{\rm pend}\Cmode)(\tilde y,\tilde z_\sigma)
   =\frac{\displaystyle\int_{Y_h}\Cmode(u)\,\dd\ell_h(u)}
          {\displaystyle\int_{Y_h}\dd\ell_h(u)} .
\end{gathered}
\]
The two momentum signs $\sigma$ occur for each fixed species $s$. Changing
variable from $\tilde z_\sigma$ to $h$ gives the one-dimensional integral
\[
\begin{aligned}
 C_{\rm P}
 &=\frac1{2\pi}\sum_{\sigma=\pm1}\int_{-1}^\infty\!\int_{Y_h}
        \left(\frac{\int_{Y_h}\Cmode\,\dd\ell_h}
                   {\int_{Y_h}\dd\ell_h}\right)^2
             \dd\ell_h(\tilde y)\,\dd h\\
 &=\frac1\pi\int_{-1}^{\infty}
    \frac{(\int_{Y_h}\Cmode\,\dd\ell_h)^2}{\int_{Y_h}\dd\ell_h}\,\dd h .
\end{aligned}
\]
For $-1<h<1$ the two halves of the trapped orbit give the same
ratio. For $h>1$ each free particle traverses the full period. Hence
\[
\begin{aligned}
 h\downarrow-1&:\quad \sup_{u\in Y_h}|u|=\arccos(-h)\longrightarrow0,\qquad
      \mathcal P_{\rm pend}\Cmode\longrightarrow\sqrt2 ,\\
 h\to\infty&:\quad (1+\cos u/h)^{-1/2}
       =1-\frac{\cos u}{2h}+O(h^{-2}),\qquad
 \mathcal P_{\rm pend}\Cmode=-\frac{\sqrt2}{4h}+O(h^{-2}).
\end{aligned}
\]
The mean is bounded on bounded energy sets of finite phase volume. These
limits give $0<C_{\rm P}<\infty$.

\lead{The limit at $\lambda=k\sqrt{\varepsilon}\,\gamma$}
Let $\gamma>0$. For fixed $p$ with $d>0$ and a regular limiting orbit,
\eqref{eq:observablelimit} gives
\[
 m_0=1,\qquad
 m_n=\frac{k^2\varepsilon\gamma^2}
               {k^2\varepsilon\gamma^2+n^2\omega_{\mathcal O}^2}
 \longrightarrow
 \frac{\tau^2}{\tau^2+n^2\omega_{\rm P}^2}\quad(n\ne0),
 \qquad \tau=\gamma\sqrt{m_*/d}.
\]
For $0<\gamma_0\le\gamma\le\Gamma$, the tail with $|n|>N$ is
bounded by $\sup_{|n|>N}m_n\|H_{X_0}\|_\infty^2
=O_{p,\mathcal O,\Gamma}(N^{-2})$ uniformly for small $\varepsilon$.
Thus the Fourier sums converge uniformly on this interval at each
such orbit. Applying \eqref{eq:orbitseries} in \eqref{eq:orbitmain}
and using \eqref{eq:domorbit} in $(y,z,p)$ gives
\begin{equation}
 \begin{aligned}
 \lim_{\varepsilon\downarrow0}
 \frac{S_{\rm c}(k\sqrt{\varepsilon}\,\gamma,\varepsilon)}
      {\sqrt{\varepsilon}}
 &=2\sigma_l\int_\R w_*(p)\sqrt{m_*d}\,d^2
         F_{\rm P}\big(\gamma\sqrt{m_*/d}\big)\dd p\\
 &=\mathcal D(\gamma),
 \end{aligned}
 \label{eq:scaledseries}
\end{equation}
where for $\tau>0$
\[
 F_{\rm P}(\tau)
 =\int\sum_{n\in\mathbb Z}
       \frac{\tau^2|\widehat{\Cmode}_n|^2}
            {\tau^2+n^2\omega_{\rm P}^2}\,\dd\Gamma_{\rm P}.
\]
We set the integrand in \eqref{eq:scaledseries} to zero at $d=0$.
Write $(\tilde y(\theta),\tilde z(\theta))=
\Phi_{\rm P}^{\theta}(\tilde y,\tilde z)$ as in \eqref{eq:pendaverage}.
The multipliers in $F_{\rm P}$ are those of the symmetric exponential average
\[
 \int_0^\infty \tau e^{-\tau\theta}
  \frac{\Cmode(\tilde y(\theta))+\Cmode(\tilde y(-\theta))}{2}
  \dd\theta.
\]
By Parseval on each invariant set $H_{\rm P}\le E$, integrating
this average against $\Cmode(\tilde y)$ gives the corresponding
truncated integral for $F_{\rm P}$. The estimates below justify
$E\to\infty$.
The convergence in \eqref{eq:scaledseries} is locally uniform for
$\gamma>0$. The formula also holds at $\gamma=0$ by
\eqref{eq:innerstatic}, with $F_{\rm P}(0)=\CP$.

\lead{The limits of $F_{\rm P}$}
On a regular pendulum orbit the exponential average of a periodic
function tends to its time average as $\tau\downarrow0$. Equivalently,
$m_n\to\mathbf1_{\{n=0\}}$, with $\tau$ in place of $\lambda$.
For $0\le\tau\le1$ the estimate on passing orbits bounds the symmetric
average of $\Cmode$ by $C/(1+\tilde z^2)$. Integrating first on bounded
pendulum energy sets, where the orbit mean is an orthogonal projection,
and then using this tail gives
\[
 \lim_{\tau\downarrow0}F_{\rm P}(\tau)
 =\int \Cmode\,\mathcal P_{\rm pend}\Cmode\,\dd\Gamma_{\rm P}
 =\int|\mathcal P_{\rm pend}\Cmode|^2\dd\Gamma_{\rm P}=\CP .
\]

For $\tau\to\infty$ set $\tilde z=\tau u$ and write $r=\tau\theta$ in the
symmetric exponential average. The rescaled flow satisfies
\[
 \frac{\dd\tilde y}{\dd r}=u,\qquad
 \frac{\dd u}{\dd r}=-\tau^{-2}\sin\tilde y .
\]
On bounded $r$ intervals the orbit therefore converges to
$\tilde y(r)=\tilde y(0)+ru$. In $F_{\rm P}(\tau)/\tau$ the Jacobian
$\dd \tilde z=\tau\,\dd u$ cancels the denominator. The remaining time average
has limit
\[
 \int_0^\infty e^{-r}
   \frac{\Cmode(\tilde y+ru)+\Cmode(\tilde y-ru)}2\,\dd r
 =\Cmode(\tilde y)\int_0^\infty e^{-r}\cos(ru)\,\dd r
 =\frac{\Cmode(\tilde y)}{1+u^2}.
\]
Indeed for $\tau\ge1$ and $|u|$ large the pendulum orbit is passing,
its frequency is $\gtrsim |\tilde z|$, its cosine mean is $O(|\tilde z|^{-2})$,
and $\sum_{n\ne0}m_n\le C\tau^2/\tilde z^2=C/u^2$.
For bounded $u$ use the sup norm. The resulting bound $C/(1+u^2)$
gives
\[
 \lim_{\tau\to\infty}F_{\rm P}(\tau)/\tau
 =\av{\Cmode^2}\int_\R\frac{\dd u}{1+u^2}=\pi,\qquad
 |F_{\rm P}(\tau)|\le C(1+\tau)\quad(\tau\ge0).
\]

\lead{Stability and growth rates}
By the bound on $F_{\rm P}$, the integrands in \eqref{eq:scaledseries}
for $\mathcal D(\gamma)$ on $0\le\gamma\le1$ and for
$\mathcal D(\gamma)/\gamma$ on $\gamma\ge1$ are both bounded by
\[
 C|w_*(p)|\big(\sqrt{m_*}\,d^{5/2}+m_*d^2\big).
\]
Dominated convergence in $p$ therefore gives
\begin{equation}
 \begin{aligned}
 \mathcal D(0)&=\lim_{\gamma\downarrow0}\mathcal D(\gamma)
                  =\CP\,\IP,\\
 \lim_{\gamma\to\infty}\frac{\mathcal D(\gamma)}{\gamma}
    &=2\pi\sigma_l\int_\R w_*(p)m_*d_l^2\dd p=\pi\JP .
 \end{aligned}
 \label{eq:tracedirection}
\end{equation}
For $K_{\rm o}<K$, \eqref{eq:innerstatic} and
Proposition~\ref{pr:cosinesign}(a) give instability if $\IP<0$.
Under \eqref{eq:waveweight}, part (b) gives spectral stability
if $\IP>0$ or $S_{\rm c}(0,\varepsilon)=0$. When $\IP=0$ the
expansion alone leaves the sign of the remainder open.

For either ordering of $K$ and $K_{\rm o}$, suppose $\IP\JP<0$.
Since $\CP>0$, \eqref{eq:tracedirection} gives fixed
$0<\gamma_1<\gamma_2$ with
$\mathcal D(\gamma_1)\mathcal D(\gamma_2)<0$.
We need \eqref{eq:scaledseries} only at these two values. For
small $\varepsilon>0$,
\[
 S_{\rm c}(k\sqrt{\varepsilon}\,\gamma_1,\varepsilon)
 S_{\rm c}(k\sqrt{\varepsilon}\,\gamma_2,\varepsilon)<0 .
\]
By continuity there is a zero $\lambda_\varepsilon$ between the two
arguments. Equations \eqref{eq:fullblocks} and \eqref{eq:recon}
give a purely growing mode. The half-period translation takes
$Z_\varepsilon$ to $Z_{-\varepsilon}$ and $\Cmode$ to $-\Cmode$.
The two signs in the quadratic form cancel, so
$S_{\rm c}(\lambda,-\varepsilon)=S_{\rm c}(\lambda,\varepsilon)$.
This proves \eqref{eq:thmstatictrace} and
\[
 k\sqrt{|\varepsilon|}\,\gamma_1<\lambda_\varepsilon
              <k\sqrt{|\varepsilon|}\,\gamma_2
\]
for either sign of the amplitude.
\end{proof}

\section{Vanishing of the energy derivative at zero longitudinal momentum}\label{sec:passing}

In this section, we consider the case where the energy derivative vanishes at zero longitudinal momentum, and prove Theorem~\ref{th:main}\textup{(ii)}. When $w_*\equiv0$, the limit in \eqref{eq:scaledseries} vanishes for every fixed $\gamma\ge0$. To prove Theorem~\ref{th:main}(ii), we expand $w_{q_*}$ in energy at the curve $e=e_*(p)$. Recall that
\begin{equation}
 w_*(p)=w_{q_*}(e_*(p),p)=0\quad(p\in\R),\qquad
 \alpha(p)=\partial_e w_{q_*}(e_*(p),p).
 \label{eq:zzero}
\end{equation}
The support of $\partial_e\mu_{q_*}$ can reach $e=e_*(p)$. We estimate the error terms with $|\mu_e^\pm|$ and keep $\mu_e^\pm$ itself in the principal terms, allowing either sign on the wave.

\begin{proof}[Proof of Theorem~\ref{th:main}\textup{(ii)}]
It suffices to give proof for the case $\varepsilon>0$ (apply a half-period translation if necessary). 
Recall that $X_0=l\Cmode$, $b_l(v)=l_2\hat v_2-l_1$ and $d=d_l(p)$.
Write $\dd\Gamma_0=\dd y\,\dd v/(2\pi)$. Throughout this calculation, $p$ denotes $p^s$ when we hold the invariant fixed, and $p$ denotes $v_2$ when we subtract the free passing term at the same physical momentum.

\lead{A consequence of monotonicity}
At $v_1=0$, fixed $p=p^s$ and $y=0,\pi$,
\[
 e^s-e_*(p)=s \varepsilon(l_1-l_2U(p))\cos y+O(\varepsilon^2),\qquad q(\varepsilon)-q_*=O(\varepsilon^2).
\]
Under \eqref{eq:waveweight} along the branch, Taylor expansion at
the points in \eqref{eq:zzero} gives
$0\le\pm\varepsilon d\,\alpha(p)+O(\varepsilon^2)$.
Thus $\alpha=0$ wherever $d>0$. The set $d=0$ contains at most one
point, so continuity gives $\alpha\equiv0$. The homogeneous one-sided
Taylor expansion gives $\alpha_2\ge0$. Both potentials vanish at
$y=\pi/2$ by evenness and half-period antisymmetry. Consequently
$w_{q,2}=\lim_{\varepsilon\to0}\varepsilon^{-2}w_{q(\varepsilon)}(e_*,p)\ge0$.

We return to the general case, without any sign assumption on $w_*(p)$. Let $r_0=1$ under \eqref{eq:zzero} and $r_0=2$ if, in addition, $\alpha\equiv0$.
Smoothness, compact momentum support and $q(\varepsilon)-q_*=O(\varepsilon^2)$ give
\begin{equation}
 |w_\varepsilon^s|\le C(v_1^2+\varepsilon)^{r_0},\qquad |W(v)|\le C|v_1|^{2r_0}.
 \label{eq:zweight}
\end{equation}
In the simple-zero calculation the integrand for $\crr$ can behave as
\[
 W H_l^2\sim \frac{\alpha(p)m_*(p)d^4}{2v_1^2}
 \quad(v_1\to0,\ v_2=p,\ \alpha(p)d\ne0).
\]
Thus cancellation of $D_{3/2,l}$ alone does not justify using
\eqref{eq:zexp}.

\lead{Estimate of $\mathcal P^sH_X$}
For any mean-zero field pair $X=(\phi,\psi)$ in the selected space,
\eqref{eq:meanbound} gives
\begin{equation}
 |\mathcal P^sH_X|\le \frac{C\varepsilon}{v_1^2+\varepsilon}\|X\|_{H^1_y},
 \qquad H_X=\hat v_2\psi-\phi .
 \label{eq:zaverage}
\end{equation}
By \eqref{eq:projpair} and \eqref{eq:zweight}--\eqref{eq:zaverage},
the norm of the orbit term in \eqref{eq:weak} at $\lambda=0$ is bounded by
\[
 C \varepsilon^2\int_{|v_1|\le C}(v_1^2+\varepsilon)^{r_0-2}\dd v_1
 \ \le\ \begin{cases}C \varepsilon^{3/2},&r_0=1,\\ C \varepsilon^2,&r_0=2.\end{cases}
\]
The local form changes by $O(\varepsilon^2)$ by species symmetry. Its normalized
diagonal, using $\av{\Cmode^2\cos^2y}=3/4$ and \eqref{eq:introbranch}, is
\[
 \chi(k^2-K(q))-\tfrac12 H_3 \varepsilon^2\av{\Cmode^2\cos^2y}
       =-\tfrac14 H_3\varepsilon^2+O(\varepsilon^4).
\]
In this calculation varying $l(q)$ adds only $O(\varepsilon^4)$, since
$l(q)-l(q_*)=O(\varepsilon^2)$ and the form at $q_*,k_0$ annihilates $X_0$.
The uniformly bounded complementary inverse in \eqref{eq:commonresidual}
therefore gives
\begin{equation}
 S_{\rm c}(0,\varepsilon)=-\tfrac14 H_3\varepsilon^2+
  \sigma_l\sum_s\int w_\varepsilon^s|\mathcal P^sH_{X_0}|^2\dd\Gamma_0+
   \begin{cases}O(\varepsilon^3),&r_0=1,\\ O(\varepsilon^4),&r_0=2.\end{cases}
 \label{eq:zdiag}
\end{equation}

\lead{The term of order $\varepsilon^{3/2}$}
At a fixed invariant $p=p^s$, let $v_1=\sqrt{\varepsilon}\,z$. Equations \eqref{eq:zweight} and \eqref{eq:zaverage} give the integrable bound
\[
 \varepsilon^{-1}|w_\varepsilon^s|\,|\mathcal P^s H_{X_0}|^2
 \le C\mathbf1_{\{|p|\le C\}}/(1+z^2).
\]
For $d>0$ use the change of variables in \eqref{eq:rescaledpend}.
By \eqref{eq:pend} and \eqref{eq:observablelimit}, on each regular
limiting orbit,
\[
 \frac{e^s-e_*(p)}\varepsilon\longrightarrow dH_{\rm P},\qquad
 \frac{w_\varepsilon^s}\varepsilon\longrightarrow \alpha(p)dH_{\rm P},\qquad
 |\mathcal P^sH_{X_0}|^2\longrightarrow d^2|\mathcal P_{\rm pend}\Cmode|^2 .
\]
The bound above is integrable in $(y,z,p)$ independently of $d$.
Since the exceptional orbits have measure zero, dominated convergence gives
\[
 \varepsilon^{-3/2}S_{\rm c}(0,\varepsilon)\longrightarrow
  2\sigma_l\int\alpha(p)\,d^3\sqrt{m_*d}\dd p
        \int H_{\rm P}|\mathcal P_{\rm pend}\Cmode|^2\dd\Gamma=D_{3/2,l}.
\]
The integral is over both trapped and free particles. Both directions
of motion of the free particles are included.

\lead{The terms of order $\varepsilon^2$ and $\varepsilon^{5/2}$}
Assume now $\alpha\equiv0$. Put
$\xi=m/r$ and $D_l=l_1\partial_e+l_2\partial_p$ in the variables $(e,p)$.
On a free orbit $v_1$ has a fixed sign. With
$(e',p')=(e-s\phi_\varepsilon^0,p-s\psi_\varepsilon^0)$ we have
\[
 \left|\frac{\dd t}{\dd y}\right|=\frac{m(e')}{k r(e',p')},
 \qquad
 \mathcal P^s H_{X_0}
 =\frac{\av{\Cmode(l_2p'-l_1m(e'))/r(e',p')}}{\av{\xi(e',p')}} .
\]
Since $\xi^{-1}D_l[(l_2p-l_1m)/r]=H_l$, expansion at fixed
$v$ gives, for $|v_1|\ge B\sqrt{\varepsilon}$,
\begin{equation}
 \mathcal P^sH_{X_0}
       =-\frac{s\varepsilon}{\sqrt2}H_l(T(v),v_2)+O(\varepsilon^2/|v_1|^4).
 \label{eq:zouter}
\end{equation}
Indeed the first two derivatives of $(l_2p-l_1m)/r$ are
$O(|v_1|^{-3})$ and $O(|v_1|^{-5})$ on this set. The reciprocal
of the denominator is $O(|v_1|)$ and its relative variation is
$O(\varepsilon/v_1^2)$. The constant term due to the initial position vanishes
since $\av{\Cmode}=0$.

It is important to perform the subtraction at the same momentum
$v$, since $p^s$ varies with the equilibrium. Let $p=v_2$ and write
\[
 B_\varepsilon^s=w_\varepsilon^s|\mathcal P^sH_{X_0}|^2
                  -\tfrac12\varepsilon^2 W(v)H_l(T(v),p)^2 .
\]
For $|v_1|\ge B\sqrt{\varepsilon}$, Taylor's formula gives
$|w_\varepsilon^s-W|\le C\varepsilon v_1^2$ and $|H_l|\le C/|v_1|^2$ on the support.
For $|v_1|\le B\sqrt{\varepsilon}$ use \eqref{eq:zweight} with $r_0=2$. We obtain
\begin{equation}
 |B_\varepsilon^s|\le
 \begin{cases}C\varepsilon^3/v_1^2,&|v_1|\ge B\sqrt{\varepsilon},\\ C\varepsilon^2,&|v_1|\le B\sqrt{\varepsilon},\end{cases}
 \qquad
 \frac{|B_\varepsilon^s(y,\sqrt{\varepsilon}\,z,p)|}{\varepsilon^2}
          \le\frac{C\mathbf1_{\{|p|\le C\}}}{1+z^2}.
 \label{eq:zdom}
\end{equation}
It follows from \eqref{eq:zdiag} that
\begin{equation}
 \frac{S_{\rm c}(0,\varepsilon)-\crr \varepsilon^2}{\varepsilon^{5/2}}
  =\sigma_l\sum_s\int
       \frac{B_\varepsilon^s(y,\sqrt{\varepsilon}\,z,p)}{\varepsilon^2}
       \frac{\dd y}{2\pi}\dd z\dd p+O(\varepsilon^{3/2}) .
 \label{eq:staticsub}
\end{equation}
For $d>0$, put $z=\sqrt{m_*d}\,\tilde z$ as above. Then for almost every $(y,\tilde z)$,
\[
 \varepsilon^{-2}w_\varepsilon^s\to\alpha_2 d^2H_{\rm P}^2+w_{q,2},\qquad
 \tfrac12 W H_l^2\to\tfrac18\alpha_2 d^4,\qquad
 |\mathcal P^sH_{X_0}|^2\to d^2|\mathcal P_{\rm pend}\Cmode|^2 .
\]
Equations \eqref{eq:zdom}--\eqref{eq:staticsub} now yield \eqref{eq:zexp} with
\begin{equation}
 C_2=\int\left[H_{\rm P}^2|\mathcal P_{\rm pend}\Cmode|^2-\tfrac18\right]\dd\Gamma .
 \label{eq:zrenorm}
\end{equation}
Write $\Pi=\mathcal P_{\rm pend}$. As $H_{\rm P}\to\infty$,
\[
 \Pi\Cmode=-\frac{\sqrt2}{4H_{\rm P}}+O(H_{\rm P}^{-2}),
\]
so the subtracted integrand is integrable. Averaging the identity
$D_{\rm P}(z\sin y)=-1+3\cos^2y+2H_{\rm P}\cos y$ gives
\[
\begin{gathered}
 H_{\rm P}\Pi\Cmode=-\frac{1+3\Pi\cos(2y)}{2\sqrt2},\\
 \int_{\{H_{\rm P}\le E\}}\Pi\cos(2y)\,\dd\Gamma
 =\av{2\sqrt{2(E+\cos y)}\cos(2y)}\to0 .
\end{gathered}
\]
Since $\Pi\cos(2y)=O(H_{\rm P}^{-2})$ at high energies, \eqref{eq:zrenorm}
equals $\tfrac98\int|\Pi\cos(2y)|^2\dd\Gamma>0$ as in \eqref{eq:zfraction}.
All estimates above bound absolute values and so allow both signs of $w_\varepsilon^s$.

\lead{Dependence on $\lambda$}
For each pair $(F,\kappa)$ in part (ii), let $\lambda=\sigma \varepsilon^{\kappa/2}$, where $\sigma$ varies in a bounded
subset of $[0,\infty)$. On subtracting the value at $\lambda=0$
only the nonconstant Fourier modes along an orbit remain. Their
multipliers are $m_n=\lambda^2/(\lambda^2+n^2\omega^2)$, $n\ne0$.
By Parseval's identity their contribution is at most
$\min(1,\lambda^2/\omega^2)\|H_X\|_\infty^2$.
On the invariant set, $\min_{\rm orbit}|v_1|\le B\sqrt{\varepsilon}$, all $|v_1|\le C_B\sqrt{\varepsilon}$, and $|w_\varepsilon^s|\le C_B \varepsilon^{r_0}$. There $\omega/\sqrt{\varepsilon}$ has a positive limit at almost every regular rescaled point with $d>0$ and $\lambda/\sqrt{\varepsilon}\to0$. Dominated convergence in $(y,z,p)$ gives
\[
 \int_{\min |v_1|\le B\sqrt{\varepsilon}}|w_\varepsilon^s|
        \sum_{n\ne0}m_n|H_{X,n}|^2\dd\Gamma_0
   =o(\varepsilon^{r_0+1/2})\|X\|_{H^1}^2=o(\varepsilon^\kappa)\|X\|_{H^1}^2 .
\]
The little-$o$ is needed at $\kappa=3/2$ and $5/2$.
On the remaining passing orbits $\omega\ge c|v_1|$ and
$|w_\varepsilon^s|/\omega^2\le C|v_1|^{2r_0-2}$ on the compact support. At fixed
$v_1\ne0$ the angle tends to the spatial angle, $\omega\to\sqrt K|\hat v_1|$,
and the two harmonics $n=\pm1$ carry the full weight $b_l(v)^2$ for $X_0$.
The mixed field blocks are $O(\varepsilon^{\min(2,r_0+1/2)}+\lambda^2)$ by the
same estimates and polarization. Their squares are $o(\varepsilon^\kappa)$.
Thus
\begin{equation}
 \frac{S_{\rm c}(\sigma \varepsilon^{\kappa/2},\varepsilon)-S_{\rm c}(0,\varepsilon)}{\varepsilon^\kappa}
   \longrightarrow
 \sigma_l\sigma^2\left[l_2^2+
        \frac{2}{K}\int W\frac{b_l^2}{\hat v_1^2}\dd v\right]
 =\br\sigma^2 .
 \label{eq:zrealrate}
\end{equation}
The proof holds along every bounded sequence $\sigma(\varepsilon)\to\sigma$.
It establishes compact-uniform convergence on the positive real axis,
including zero. Imaginary-axis reconstruction in (iii) uses the
additional gap \eqref{eq:passgap}.

\lead{Existence of a purely growing mode}
Equations \eqref{eq:zdiag} and \eqref{eq:slopemoment} give
\eqref{eq:linearzero}. At $\alpha\equiv0$, the dominated limit in
\eqref{eq:staticsub} gives \eqref{eq:zexp} with $\df$ from
\eqref{eq:zfraction}. For a nonzero leading coefficient the alternatives are
\[
 (F,\kappa)=(D_{3/2,l},3/2)\quad\text{in \eqref{eq:linearzero}},
 \qquad
 (F,\kappa)=
 \begin{cases}(\crr,2),&\crr\ne0,\\
               (\df,5/2),&\crr=0,\ \df\ne0
 \end{cases}
 \quad\text{in \eqref{eq:zexp}} .
\]
Hence $\sgn S_{\rm c}(0,\varepsilon)=\sgn F$. Suppose $K_{\rm o}<K$.
For $F<0$ Proposition~\ref{pr:cosinesign}(a) gives instability.
For $F>0$ and \eqref{eq:waveweight}, part (b) gives stability.
If all these coefficients vanish, the exact test \eqref{eq:iff}
still applies under \eqref{eq:waveweight}. For sign-changing weights
the signed integral in place of the last square in \eqref{eq:squares}
need not be nonnegative.

For either ordering of $K$ and $K_{\rm o}$, if $F\br<0$ put
$\sigma_*=\sqrt{-F/\br}$. Equation \eqref{eq:zrealrate} gives
\begin{equation}
 \varepsilon^{-\kappa}S_{\rm c}(\sigma \varepsilon^{\kappa/2},\varepsilon)\longrightarrow F+\br\sigma^2
 \quad\text{locally uniformly for real }\sigma\ge0 .
 \label{eq:zerobracket}
\end{equation}
For $0<\eta<\sigma_*$ the right side has opposite signs at
$\sigma_*-\eta$ and $\sigma_*+\eta$. By continuity there is a zero
between these points for all sufficiently small $\varepsilon$. Choosing a
nearest zero to $\sigma_*$ and letting $\eta\downarrow0$, we obtain
$\lambda_\varepsilon/\varepsilon^{\kappa/2}\to\sigma_*$. The corresponding growing mode
is given by \eqref{eq:recon}.

Finally, suppose only that $W\ge0$ on $\R^2$ at $q_*$, with no
monotonicity assumption on the wave. For every $p$,
$w_{q_*}(e_*(p)+h,p)\ge0$ for $h\ge0$. Its right derivative at
$h=0$ gives $\alpha\ge0$. Equation
\eqref{eq:jac} precludes $l_2=0$, since it would give
$K=-2\int W\dd v\le0$. Since $d_l>0$ almost everywhere,
Lemma~\ref{lem:pendbound} below and \eqref{eq:bc}, \eqref{eq:slopemoment} yield
\[
 \sigma_l\br>0,\qquad
 \alpha\not\equiv0\ \Longrightarrow\
 \sigma_lD_{3/2,l}<0\ \Longrightarrow\ D_{3/2,l}\br<0 .
\]
Taking $\kappa=3/2$ in \eqref{eq:zerobracket} gives the asserted $|\varepsilon|^{3/4}$ rate in both VM and RVM. Choose $p$ with $d_l(p)\alpha(p)>0$. At $v_1=0$, $v_2=p-s\psi_\varepsilon^0(y)$ and $y=0,\pi$, the two values of $w_\varepsilon^s$ are $\pm\varepsilon d_l(p)\alpha(p)+O(\varepsilon^2)$, in some order. This proves the change of sign on the wave. A half-period translation recovers all formulas for $\varepsilon<0$.
\end{proof}

\begin{lemma}[Sign of $C_1$]\label{lem:pendbound}\normalfont
Let $\mathcal P_{\rm pend}$ be the orbit average in \eqref{eq:pendaverage}.
The constant $C_1$ in \eqref{eq:slopemoment} satisfies
\begin{equation}
 C_1=\int_{\T\times\R} H_{\rm P}
       |\mathcal P_{\rm pend}(\sqrt{2}\cos y)|^2\dd\Gamma
       \le -\frac{13}{420}<0 .
 \label{eq:pendbound}
\end{equation}
\end{lemma}

\begin{proof}
Write $c=\cos y$. On each regular energy level $H_{\rm P}=h$ set
\[
 a(h)=(\mathcal P_{\rm pend}c)|_{H_{\rm P}=h},\qquad
 (\Omega,B)(h)=\int_{H_{\rm P}<h}(1,c)\dd\Gamma .
\]
For $h>1$ the two passing directions have the same average $a(h)$.
With $Y_h=\{y\in\T:h+c>0\}$ and $\dd\ell_h=\dd y/\sqrt{2(h+c)}$,
integration in $z$ gives
\[
 (\Omega,B)(h)=\frac1\pi\int_{Y_h}(1,c)\sqrt{2(h+c)}\dd y .
\]
Differentiating in $h$ and integrating
$\partial_y(\sin y\sqrt{2(h+c)})$ over $Y_h$, we obtain
\[
 \begin{aligned}
 (\Omega',B')&=\pi^{-1}\int_{Y_h}(1,c)\dd\ell_h,\qquad
 B'=a\Omega'=\Omega/2-h\Omega',\\
 B&=\pi^{-1}\int_{Y_h}(1-c^2)\dd\ell_h=2hB'+2(\Omega'-B),\\
 3B&=h\Omega+2(1-h^2)\Omega'.
 \end{aligned}
\]
At a simple turning point the square root vanishes and its first
derivatives are integrable. The identity for $3B$ expresses $\Omega'$
in terms of $\Omega$ and $B$ on $(-1,1)$ and $(1,\infty)$.
Differentiating there and using $a=\Omega/(2\Omega')-h$ gives
\[
 \begin{aligned}
 4(1-h^2)\Omega''&=\Omega,\qquad
 2(h^2-1)a'=1+2ha+a^2,\\
 \big[(h^2-1)\Omega'a^2\big]'&=\tfrac12(7ha^2+a^3+2a)\Omega'.
 \end{aligned}
\]
Since $2(h^2-1)\Omega'=h\Omega-3B$, the product
$(h^2-1)\Omega'$ vanishes at $-1$ and has equal one-sided limits at $1$.
These limits are zero because $\Omega'>0$ and $h^2-1$ changes sign.
As $h\to\infty$, expansion in $1/h$ gives
$\Omega',B=O(h^{-1/2})$ and $a=O(h^{-1})$. Hence
\[
 \big[(h^2-1)\Omega'a^2\big]_{-1}^{1}
 =\big[(h^2-1)\Omega'a^2\big]_{1}^{\infty}=0,\qquad
 \int_{-1}^{\infty}a\dd\Omega=B(\infty)-B(-1)=0 .
\]
Integrating the last differential identity with $\dd\Omega=\Omega'(h)\dd h$
now yields
\[
 C_1=2\int_{-1}^\infty ha^2\dd\Omega
     =-\tfrac27\int_{-1}^\infty a^3\dd\Omega .
\]
For $0<u<1$ put $a_{\rm f}=a(2/u-1)$, $a_{\rm t}=a(2u-1)$,
$\rho=(1-u)^{1/4}$ and $g=(\rho-1)/(\rho+1)$. At $h=2/u-1$,
\[
  2(h^2-1)\frac{\dd g}{\dd h}-(1+2hg+g^2)
      =\frac{2\rho(1-\rho)^2}{(1+\rho)^2(1+\rho^2)}\ge0 .
\]
Hence $a_{\rm f}\ge g$. Otherwise $a-g$ would be negative and
strictly decreasing as $h$ increases, since
$2(h^2-1)(a-g)'\le(2h+a+g)(a-g)$, contradicting $a-g\to0$.

Set $y=2\theta$ for free particles and
$\sin(y/2)=\sqrt u\sin\theta$ for trapped particles. The two time
weights are proportional to $(1-u\sin^2\theta)^{-1/2}$. Thus
\[
 \begin{aligned}
 a_{\rm t}&=1-u+u a_{\rm f},\\
 \Omega'(2u-1)&=u^{-1/2}\Omega'(2/u-1)
    =\frac2\pi\int_0^{\pi/2}\frac{\dd\theta}{\sqrt{1-u\sin^2\theta}}
    \in[1,\rho^{-1}] .
 \end{aligned}
\]
For the upper bound apply Cauchy--Schwarz and use
$\frac2\pi\int_0^\infty(1+\rho^4 x^2)^{-1}\dd x=\rho^{-2}$
with $x=\tan\theta$.
For $u\le3/4$, $a_{\rm t}\ge1-2u/(1+\rho)\ge1-4u/3$.
Using $a_{\rm t}\ge a_{\rm f}\ge g$ and $a_\pm=\max(\pm a,0)$,
we obtain
\[
 \begin{aligned}
 \int a_+^3\dd\Omega
 &\ge 2\int_0^{3/4}(1-4u/3)^3\dd u=\tfrac38,\\
 \int a_-^3\dd\Omega
 &\le 2\int_0^1(1+u^{-3/2})|g|^3\rho^{-1}\dd u
 \le16\int_0^1\frac{\rho^2\dd\rho}{(1+\rho)^6}=\tfrac4{15}.
 \end{aligned}
\]
Here $1-\rho^2\le\sqrt{u}$ gives $|g|\le\sqrt u/(1+\rho)^2$.
In the last integral we used $x=\rho/(1+\rho)$. Therefore
\[
 C_1=-\frac27\int_{-1}^{\infty}(a_+^3-a_-^3)\dd\Omega
 \le -\frac27\left(\frac38-\frac4{15}\right)
 =-\frac{13}{420}. \qedhere
\]
\end{proof}

\begin{lemma}[The coefficient $\crr$ in VM]\label{lem:zclass}\normalfont
Under Assumption~\ref{ass:first}, consider VM with $T(v)=|v|^2/2$.
If $w_*(p)=\alpha(p)=0$ for every $p$, then the coefficient $\crr$
in \eqref{eq:zexp} satisfies
\begin{equation}
 \sigma_l\int_{\R^2} W(v)H_l(T(v),v_2)^2\dd v=\frac{H_3}{6},
 \qquad \crr=-\frac{H_3}{12}.
 \label{eq:zclass}
\end{equation}
If, in addition, $W\ge0$ on $\R^2$, then $\sigma_l H_3>0$ and
$\br\crr<0$. No sign condition on $w_\varepsilon^s$ is required.
\end{lemma}

\begin{proof}
Set $w=w_{q_*}$ and, for $2e>p^2$, write
\[
 r=\sqrt{2e-p^2},\qquad u=l_2p-l_1,\qquad
 Q=l_2^2r^2+u^2,\qquad D_l=l_1\partial_e+l_2\partial_p .
\]
Direct differentiation gives
\[
 D_l r=-\frac{u}{r},\qquad D_l u=l_2^2,\qquad
 D_l Q=0,\qquad D_l^3(2ur)=-\frac{6Q^2}{r^5}.
\]
By compact support,
$\mu_{q_*}(e,p)=\int_0^\infty w(e+t,p)\dd t$.
Substitute this formula into \eqref{eq:introHthree} and set
$p=v_2$, $e=T(v)+t$. Integrating first over $|v_1|<r$ gives
\[
 H_3=2\sigma_l\int_{2e>p^2}2ur\,D_l^3w\dd e\dd p .
\]
Since $w=\partial_e w=0$ at $e=p^2/2$, Taylor's formula gives
$w=r^4\widetilde w(e,p)$ with $\widetilde w$ smooth up to the boundary.
Integrate by parts three times on $r>\eta$. At $r=\eta$ the boundary
terms contain the products
\[
 D_l^j(2ur)D_l^{2-j}w
   =O(\eta^{1-2j})\,O(\eta^{2j})=O(\eta),
   \qquad 0\le j\le2 .
\]
The remaining integrand is $O(r^{-1})$ near $r=0$, and
$\dd e=r\dd r$ at fixed $p$. Letting $\eta\downarrow0$ gives
\[
 H_3=-2\sigma_l\int_{2e>p^2}w D_l^3(2ur)\dd e\dd p
     =12\sigma_l\int_{2e>p^2}w\,\frac{Q^2}{r^5}\dd e\dd p .
\]
By \eqref{eq:introc}, $H_l=Q/r^2$. Summing over $v_1=\pm r$ gives
$\dd v=2\dd e\dd p/r$, so
\[
 \sigma_l\int_{\R^2}W(v)H_l(T(v),v_2)^2\dd v
 =2\sigma_l\int_{2e>p^2}w\,\frac{Q^2}{r^5}\dd e\dd p
 =\frac{H_3}{6}.
\]
Equation \eqref{eq:bc} gives $\crr=-H_3/4+H_3/6=-H_3/12$.

Suppose now that $W\ge0$. If $W\equiv0$, the integral formula for
$\mu_{q_*}$ gives $\mu_{q_*}=0$ on $2e>p^2$. Then \eqref{eq:jac}
would give $DF_{q_*}(0)=0$, contradicting $K>0$.
Thus $Q>0$ for $r>0$ implies $\sigma_l H_3>0$.
Also $l_2\ne0$ by \eqref{eq:jac}, since otherwise $K=-M\le0$.
By \eqref{eq:bc}, $\sigma_l\br>0$, whence
\[
 \br\crr=-\frac{1}{12}(\sigma_l\br)(\sigma_l H_3)<0 . \qedhere
\]
\end{proof}

\section{Distributions flat near the trapping energy}\label{sec:gapcase}
In this section, we consider the cases where distribution functions are flat near the trapping energy and prove Theorem~\ref{th:main}\textup{(iii)}. 
\begin{proof}[Proof of Theorem~\ref{th:main}\textup{(iii)}]
Recall that $X_0=l\Cmode$ and $b_l=l_2\hat v_2-l_1$.
Concerning \eqref{eq:passgap}, only the orbits carrying $w_q$ enter the orbit integral. Denote $e'=e-s\phi_\varepsilon^0(y)$ and
$p'=p-s\psi_\varepsilon^0(y)$. Uniformly on the compact set $\mathcal K$,
\eqref{eq:law} and \eqref{eq:branch} give
\begin{equation}
 v_1(y)^2=R(e')^2-(p')^2=r(e,p)^2+O(|\varepsilon|)
          \ge r_-^2/2 .
 \label{eq:agcoupled}
\end{equation}
Thus these orbits pass. Choose $\bar m$ to bound $m(e')$ there.
For small $|\varepsilon|$, $k\ge k_0/2$, so
\[
 |v_1|\ge r_-/\sqrt2,\qquad
 \omega_s=\frac{k}{\av{1/|\hat v_1|}}
       \ge \frac{k_0r_-}{2\sqrt2\,\bar m}=:\omega_{\min}>0 .
\]
Orbits on which $w_q=0$ may still be trapped.

Write $\xi=m/r$, $f=(l_2p-l_1m)/r$ and
$D_l=l_1\partial_e+l_2\partial_p$. The time element
$|\dd t|=\xi(e',p')|\dd y|/k$ and \eqref{eq:introc} give
\begin{equation}
 \mathcal P^s H_{X_0}
  =\frac{\av{\Cmode f(e',p')}}{\av{\xi(e',p')}},\qquad
 \xi^{-1}D_l f=H_l .
 \label{eq:axismean}
\end{equation}

\lead{Dependence on $\nu=\lambda^2$}
For $n\ne0$, pair the modes on the two directions on the orbit with invariants $(e,p)$. For $|\nu|<\omega_{\min}^2/2$ the paired multipliers satisfy
\[
 m_0=1,\qquad m_n=\frac{\nu}{\nu+n^2\omega_s^2},\qquad
 \left|m_n-\frac{\nu}{n^2\omega_s^2}\right|
 \le \frac{2|\nu|^2}{n^4\omega_{\min}^4}.
\]
For a particle moving in the positive direction,
\begin{equation}
 \xi_s(y)=\frac{m(e-s\phi_\varepsilon^0)}{r(e-s\phi_\varepsilon^0,p-s\psi_\varepsilon^0)},\quad
 \theta_s'(y)=\frac{\xi_s(y)}{\av{\xi_s}},\quad
 \omega_s=\frac{k}{\av{\xi_s}},\quad
 \mathcal P^s h=\frac{\av{\xi_s h}}{\av{\xi_s}} .
 \label{eq:angle}
\end{equation}
The transit time is $T_s=2\pi/\omega_s$ and the travel time between the arguments is $t=k^{-1}\int_{\rm arc}\xi_s|\dd y|$. At $0\le t\le T_s$ the paired kernel is
\begin{equation}
 \begin{aligned}
 \frac{\lambda(e^{-\lambda t}+e^{-\lambda(T_s-t)})}{2(1-e^{-\lambda T_s})}
 &=\frac1{T_s}\,\frac{\lambda T_s/2}{\sinh(\lambda T_s/2)}
                        \cosh\big(\lambda(T_s/2-t)\big)\\
 &=\frac1{T_s}\left[1+\nu\left(\frac{(T_s/2-t)^2}{2}
                        -\frac{T_s^2}{24}\right)+O(|\nu|^2)\right].
 \end{aligned}
 \label{eq:nukernel}
\end{equation}
By \eqref{eq:passgap}, $\xi_s,T_s,t$ and their derivatives with
respect to $\varepsilon$ are bounded on the common compact support. Integration at fixed $e,p$ gives a form which is smooth in $\varepsilon$ and analytic in $\nu$ in a disk independent of $\varepsilon$. Taking a smaller disk if necessary, we can invert the restriction to $\mathcal Y_l$
by a Neumann series. Denote the analytic function of $\nu$ obtained from \eqref{eq:commonresidual} by $\widetilde S_{\rm c}$, so that $\widetilde S_{\rm c}(\lambda^2,\varepsilon)=S_{\rm c}(\lambda,\varepsilon)$ for small $\lambda>0$. Denote $\widetilde S_{{\rm c},{\rm H}}(\nu;q,k)$ as the corresponding function at $Z=0$ with the same $q$ and $k$. Interchanging the species and translating by half a period shows that $\widetilde S_{\rm c}$ is even in $\varepsilon$.

\lead{Computation at $\lambda=0$}
By \eqref{eq:branch} and $\av{\Cmode^2\cos^2y}=3/4$, the local terms in the quadratic form evaluated at $X_0$ give, after normalization,
\[
 -\chi\delta-\tfrac12 H_3\varepsilon^2\av{\Cmode^2\cos^2y}+O(\varepsilon^4)
 =\left(\tfrac18-\tfrac38\right)H_3\varepsilon^2+O(\varepsilon^4)
 =-\tfrac14 H_3\varepsilon^2+O(\varepsilon^4).
\]
In \eqref{eq:axismean}, the shifts of $(e,p)$ are
$-s\varepsilon l\cos y+O(\varepsilon^3)$. Recall that $\av{\Cmode\cos y}=1/\sqrt2$, $\av{\cos y}=0$ and $\av{\Cmode\cos^2y}=0$. Taylor expansion at fixed $(e,p)$ gives, uniformly on $\mathcal K$,
\begin{equation}
 N_s=\av{\Cmode f(e',p')}=-\frac{s\varepsilon}{\sqrt2}\xi H_l+O(\varepsilon^3),\qquad
 D_s=\av{\xi(e',p')}=\xi+O(\varepsilon^2).
 \label{eq:meanratio}
\end{equation}
The Jacobian is $\xi_s\dd e\dd p$ in each passing direction. Since $\dd v=2\xi\dd e\dd p$ for the homogeneous case after summing directions,
\[
 \sum_s\int w_\varepsilon^s|\mathcal P^s H_{X_0}|^2\dd\Gamma_0
 =2\sum_s\int w_q(e,p)\frac{|N_s|^2}{D_s}\dd e\dd p
 =\varepsilon^2\int_{\R^2} W H_l^2\dd v+O(\varepsilon^4).
\]
The off-diagonal terms in \eqref{eq:fullblocks} vanish at $\varepsilon=\nu=0$. By symmetry of the two species and \eqref{eq:nukernel} they are
$O(\varepsilon^2+|\nu|)$. Thus at $\nu=0$ their product is $O(\varepsilon^4)$. Adding the local terms to the orbit integral multiplied by $\sigma_l$, we obtain \eqref{eq:thmstaticgap} with $\crr$ as in \eqref{eq:bc}. The assertions for $\crr<0$ and $\crr>0$ now follow from Proposition~\ref{pr:cosinesign} under the respective hypotheses there. For $\crr=0$ we only obtain $O(\varepsilon^4)$. Under \eqref{eq:waveweight} and $K_{\rm o}<K$, an exact zero gives spectral stability by \eqref{eq:iff}.

\lead{The roots in $\nu$}
For the homogeneous state, we choose $l(q)$ with the same normalized component $j$. Denote $\chi(q)=|l_2(q)^2-l_1(q)^2|$ and $b_{l(q)}=l_2(q)\hat v_2-l_1(q)$. The sign $\sigma_l$ is constant near $q_*$. Since $D^s=k\hat v_1\partial_y$, pairing the Fourier modes $e^{iy}$ and $e^{-iy}$ in \eqref{eq:weak} gives the multiplier $\nu/(\nu+k^2\hat v_1^2)$. The signed static form on $l(q)\Cmode$ is
\[
 \sigma_l\,l(q)^{\mathsf T}G_0\big(k^2 I-DF_q(0)\big)l(q)
 =-\chi(q)\delta,\qquad \delta=K(q)-k^2 .
\]
At $\delta=\nu=0$ both mixed terms in \eqref{eq:fullblocks} vanish. By \eqref{eq:passgap} they are $O(|\delta|+|\nu|)$, uniformly for $q$ near $q_*$. Thus
\begin{equation}
 \begin{aligned}
 \widetilde S_{{\rm c},{\rm H}}(\nu;q,k)
   ={}&-\chi(q)\delta+\sigma_l l_2(q)^2\nu\\
    &+2\sigma_l\int_{\R^2}W_q b_{l(q)}^2
                \frac{\nu}{\nu+k^2\hat v_1^2}\dd v
        +O\big((|\delta|+|\nu|)^2\big).
 \end{aligned}
 \label{eq:homdirection}
\end{equation}
Since $|\hat v_1|$ is bounded below on $\supp W_q$, differentiation under the integral gives
\[
 \partial_\nu\widetilde S_{{\rm c},{\rm H}}(0;q_*,k_0)
 =\sigma_l\left[l_2^2+\frac{2}{K}
       \int_{\R^2}W(v)\frac{b_l(v)^2}{\hat v_1^2}\dd v\right]=\br .
\]
At $\varepsilon=0$ the two equilibria coincide. Hence smoothness and
evenness in $\varepsilon$ give
\begin{equation}
 \widetilde S_{\rm c}(\nu,\varepsilon)=\crr \varepsilon^2+\br\nu
                      +O(\varepsilon^4+|\nu|\varepsilon^2+|\nu|^2).
 \label{eq:nuBexpand}
\end{equation}
At fixed $q=q_*$, or at fixed $k=k_0$ with $K'(q_*)\ne0$,
one has $|q-q_*|+|k-k_0|=O(|\delta|)$. Thus \eqref{eq:homdirection}
gives
\begin{equation}
 \widetilde S_{{\rm c},{\rm H}}(\nu;q,k)
 =-\chi\delta+\br\nu+O(\delta^2+|\nu\delta|+|\nu|^2).
 \label{eq:nuHexpand}
\end{equation}
For $\br\ne0$ the implicit function theorem gives a unique root
near zero for each equation. The roots are real for real parameters by conjugation and uniqueness. Substituting $\nu_{\rm B}=O(\varepsilon^2)$ and $\nu_{\rm H}=O(\delta)$ in \eqref{eq:nuBexpand} and \eqref{eq:nuHexpand} proves \eqref{eq:rootB} and \eqref{eq:rootH}.

For $\crr/\br<0$, \eqref{eq:rootB} gives $\lambda_\varepsilon=\sqrt{\nu_{\rm B}}=|\varepsilon|\sqrt{-\crr/\br}+O(|\varepsilon|^3)$. Equation \eqref{eq:recon} reconstructs the growing mode. For $\crr/\br>0$, take $\lambda=\pm i\sqrt{-\nu_{\rm B}}$. On $\supp w_q$ every nonzero time harmonic has $|n\omega_s|\ge\omega_{\min}$,
so the Vlasov equation is solvable along each such orbit for
sufficiently small $|\varepsilon|$. The multiplier of the constant term is one. On $\{\mu_e^s=0\}$ take $f^s=s\mu_p^s\psi$. Substitution in the field equations gives the two purely imaginary eigenvalues.
\end{proof}


\section*{Appendix. Existence and uniqueness of small periodic equilibria}\label{app:stationary}
We denote $\av h=(2\pi)^{-1}\int_0^{2\pi}h(y)\dd y$ and
$\widehat h(n)=\av{h(y)e^{-iny}}$. In all spatial norms below, the notation $y=kx$ is used.

\begin{proposition}\label{pr:smallwaves}\normalfont
Consider equilibria of the form \eqref{eq:eq} in VM or RVM.
Let $F_j$ be the right hand sides corresponding to smooth
distributions $\mu_j^s$, and let $F_*$ be that of a homogeneous
state with $F_*(0)=0$. Assume that $\sup_j\|F_j\|_{C^2}<\infty$
in a common neighborhood of zero and $DF_j(0)\to A_*=DF_*(0)$.
These conditions hold in particular for a smooth family as in
Section~\ref{sec:introphys} with $q_j\to q_*$.

\smallskip\noindent\textup{(i)}
Suppose $Z_j$ are nonconstant periodic solutions of
$-k_j^2 Z_j''=F_j(Z_j)$, with $\|Z_j\|_\infty\to0$ and
$k_j\to k_0\in(0,\infty)$. Set
$\varepsilon_j=\|Z_j-\av{Z_j}\|_\infty$. Along a subsequence,
\begin{equation}
 \begin{aligned}
 \frac{Z_j-\av{Z_j}}{\varepsilon_j}&\longrightarrow Y_*
               \quad\text{in }C^2,\qquad
      \|Y_*\|_\infty=1,\quad \av{Y_*}=0,\\
 \big(n^2k_0^2 I-A_*\big)\widehat Y_*(n)&=0
                  \qquad(n\in\mathbb Z\setminus\{0\}).
 \end{aligned}
 \label{eq:allneutral}
\end{equation}
In particular, some $n\ge1$ satisfies $\det(n^2k_0^2 I-A_*)=0$.
If all these matrices are invertible, there are no such sequences
of nonconstant waves.
For the identical species of \eqref{eq:jac} the determinant condition reads
\begin{equation}
 (n^2k_0^2+M_*)(n^2k_0^2-J_*)+V_*^2=0 .
 \label{eq:allmatrix}
\end{equation}

\smallskip\noindent\textup{(ii)}
Assume in addition a uniform $C^5$ bound on the sources, $\det A_*\ne0$,
and that exactly one $n_0\ge1$ satisfies the condition in (i), with
$n_0^2 k_0^2$ an algebraically simple eigenvalue of $A_*$. The following
description is uniform for sources $F$ with this bound and with
$|F(0)|+\|DF(0)-A_*\|$ sufficiently small. Let $z^{\rm h}$ be their
unique nearby constant solution $F(z^{\rm h})=0$, and let $K$ denote the
eigenvalue of $A=DF(z^{\rm h})$ near $n_0^2 k_0^2$. Choose a right
eigenvector $l$ with one specified nonzero component normalized to $1$,
and the left eigenvector $\ell$ with $\ell\cdot l=1$.

For each fixed such $F$, all sufficiently small nonconstant solutions
with $k$ near $k_0$ are translates of a single family $(Z_\varepsilon,k_\varepsilon)$,
uniquely parametrized by the positive half peak-to-trough amplitude $\varepsilon$
of the selected component $u$ of $Z_\varepsilon$. Conversely, every sufficiently
small $\varepsilon>0$ gives such a wave at $k=k_\varepsilon$. Center the maximum of $u$ at
$y=0$. Then $Z_\varepsilon$ is even, its least physical period is $2\pi/(n_0k_\varepsilon)$,
and $u$ decreases strictly on $0<y<\pi/n_0$. In terms of this half-height,
\begin{equation}
 \begin{aligned}
 Z_\varepsilon(y)&=z^{\rm h}+\varepsilon l\cos(n_0y)+O_{C^2}(\varepsilon^2),
             &n_0^2 k_\varepsilon^2&=K+O(\varepsilon^2),\\
 u(y)-\min u&=\varepsilon[1+\cos(n_0y)]+O_{C^2}(\varepsilon^2).
 \end{aligned}
 \label{eq:allshape}
\end{equation}
For a varying sequence, $z^{\rm h},K,l$ are evaluated at each
given distribution. No rate of convergence of the profiles is required.

\smallskip\noindent\textup{(iii)}
Suppose in addition that $F$ is odd. Then $z^{\rm h}=0$ and the
centered waves satisfy
\begin{equation}
 \begin{aligned}
 Z_\varepsilon(y+\pi/n_0)&=-Z_\varepsilon(y),\qquad u(0)=\varepsilon,\qquad
 Z_\varepsilon(y)=\varepsilon l\cos(n_0y)+O_{C^2}(\varepsilon^3),\\
 n_0^2 k_\varepsilon^2-K&=\frac{\varepsilon^2}{8}\,
       \ell\cdot D^3F(0)[l,l,l]+O(\varepsilon^4).
 \end{aligned}
 \label{eq:allodd}
\end{equation}
For $n_0=1$ and odd $F$, the branch in (ii) and \eqref{eq:allodd}
also hold in the class $Z(-y)=Z(y)=-Z(y+\pi)$ under weaker spectral
hypotheses. Keep the regularity and closeness assumptions of (ii).
It suffices that $k_0^2$ be an algebraically simple eigenvalue of
$A_*$ and that $n^2k_0^2$ be excluded for odd $n\ge3$.
Here $z^{\rm h}=0$ is fixed. The two signs of $u(0)$ correspond
to translation by $\pi$.

For the smooth family $F_q$ of Section~\ref{sec:introphys} with
$n_0=1$, the wave and $k_\varepsilon(q)$ depend smoothly on the
signed amplitude and on $q$. At $q=q_*$, if $H_3\ne0$, a nearby
prescribed $k$ admits a nonconstant wave on this branch precisely
when $(k^2-K)H_3>0$. Its positive amplitude is unique and satisfies
\[
 \varepsilon^2=\frac{8\chi}{H_3}(k^2-K)+O((k^2-K)^2).
\]
At fixed $k=k_0$, if $K'(q_*)\ne0$, there is a unique local
$q(\varepsilon)$ in the smooth extension, even when $H_3=0$.
An amplitude is admissible exactly when $q(\varepsilon)\in I$.
For any $n_0$ in (ii), an identical-species homogeneous state is
a limit of $P_0$-periodic waves if a common density multiplier
is allowed, where $P_0=2\pi/k_0$.
\end{proposition}

\begin{proof}
\emph{(i) The ODE for a small oscillation.}
Subtract the spatial mean $m_j=\av{Z_j}$ and write
$Z_j=m_j+\varepsilon_jY_j$. Then $\av{Y_j}=0$, $\|Y_j\|_\infty=1$ and,
with $A_j=DF_j(m_j)$,
\[
 F_j(m_j+\varepsilon_jY_j)
   =F_j(m_j)+\varepsilon_j A_jY_j+R_j,\qquad
 \|R_j\|_\infty\le C\varepsilon_j^2 .
\]
The average of the stationary equation gives $F_j(m_j)=-\av{R_j}$.
The normalized wave therefore satisfies the forced periodic ODE
\[
 -k_j^2Y_j''=A_jY_j+E_j,\qquad
 E_j=(R_j-\av{R_j})/\varepsilon_j,\qquad
 \|E_j\|_\infty\le C\varepsilon_j,\qquad A_j\longrightarrow A_* .
\]
The last convergence follows from $m_j\to0$ and the uniform $C^2$ bound.
Integrating twice gives
\[
 Y_j(y)=Y_j(0)+yY_j'(0)
       -\frac{1}{k_j^2}\int_0^y(y-z)\big(A_jY_j(z)+E_j(z)\big)\dd z .
\]
At $y=2\pi$ periodicity bounds $Y_j'(0)$ uniformly. Pass to a subsequence
on which the two initial values converge. Continuous dependence for this
linear initial-value problem gives convergence in $C^1[0,2\pi]$ to the
solution of $-k_0^2 Y_*''=A_*Y_*$ with the limiting data. The differential
equation gives convergence in $C^2$. The limit is periodic, has mean zero
and has supremum norm one. Its $n$th Fourier coefficient satisfies
\eqref{eq:allneutral}, so some $n\ne0$ has
$\det(n^2k_0^2 I-A_*)=0$. This proves the exclusion of nonconstant small
waves when all those matrices are invertible. Equation \eqref{eq:jac}
gives \eqref{eq:allmatrix} for identical species.

\smallskip\noindent\emph{(ii) Solving the periodic ODE near one neutral harmonic.}
First solve $F(z^{\rm h})=0$. Since $DF(0)$ is close to the invertible
$A_*$ and $F(0)$ is small, $z\mapsto z-A_*^{-1}F(z)$ is a contraction
of a common small ball into itself. Measure the oscillation from its
unique fixed point. With $Y=Z-z^{\rm h}$ and $A=DF(z^{\rm h})$ the
boundary-value problem becomes
\[
 \begin{gathered}
 -k^2Y''-AY=N(Y),\qquad (Y,Y')(2\pi)=(Y,Y')(0),\\
 N(Y)=F(z^{\rm h}+Y)-AY,\qquad N(0)=0,\quad DN(0)=0 .
 \end{gathered}
\]
At $n_0^2 k^2=K$, the unforced periodic solutions are linear combinations
of $l c$ and $l d$, where $c(y)=\cos(n_0y)$ and $d(y)=\sin(n_0y)$.
For a perturbed solution, translate $y$ so the $n_0$th harmonic of
$\ell\cdot Y$ is $t c$. Using $Al=Kl$, $A^{\mathsf T}\ell=K\ell$
and $\ell\cdot l=1$, write
\[
 \Pi h=2l\big(\av{c\,\ell\cdot h}\,c+\av{d\,\ell\cdot h}\,d\big),
 \qquad Y=t l c+W,\qquad \Pi W=0 .
\]
We allow signed $t$ and choose $t>0$ after fixing the phase. For a
periodic force $f$ with $\Pi f=0$, the Fourier equations for the solution
of $-k^2W''-AW=f$ with $\Pi W=0$ are
\[
 (n^2k^2 I-A)\widehat W(n)=\widehat f(n),\qquad
 \ell\cdot\widehat W(\pm n_0)=0 .
\]
For $|n|=n_0$ solve on $\ker\ell=\{w:\ell\cdot w=0\}$. For the other $n$ the full matrix
is invertible, including $-A$ at $n=0$. The finitely many low-frequency
inverses are uniformly bounded near the homogeneous state and the others are
$O(n^{-2})$. Denote the solution by $\mathcal R_{k,\perp}f$, so
$\|\mathcal R_{k,\perp}f\|_{H^2}\le C\|f\|_{L^2}$.

Starting at $W=0$, iterate the solution of the forced equation with
right hand side $(I-\Pi)N(tlc+W)$. The unique small solution satisfies
\begin{equation}
 W=\mathcal R_{k,\perp}(I-\Pi)N(tlc+W),\qquad
 \|W\|_{C^2}\le C|t|^r,\qquad
 r=\begin{cases}3,&F\text{ odd and }z^{\rm h}=0,\\2,&\text{in general}.\end{cases}
 \label{eq:allcompl}
\end{equation}
Indeed $|N(Y)|\le C|Y|^r$ and $|DN(Y)|\le C|Y|^{r-1}$. On an $H^2$
ball of radius $b$, the iteration has Lipschitz constant
$C(|t|+b)^{r-1}<1/2$ for $b,|t|$ small, and its first iterate is
$O_{H^2}(|t|^r)$. This gives the $H^2$ bound. The equation
$-k^2 W''=AW+(I-\Pi)N(tlc+W)$ gives the stated $C^2$ bound. The
implicit function theorem gives $W=W(t,k)$ of class $C^5$. Every
sufficiently small periodic solution enters this construction, since
its ODE gives $\|Y\|_{H^2}\le C\|Y\|_\infty$. If $t=0$, uniqueness
in \eqref{eq:allcompl} gives $W=0$.

For the remaining equation project the force onto $lc$ and $ld$.
Reflection about $0$ and translation by $2\pi/n_0$ preserve $tlc$ and
\eqref{eq:allcompl}. Uniqueness gives the same symmetries for $W$.
Consequently
\[
  \av{d\,\ell\cdot N(Y)}=0,\qquad
  (n_0^2 k^2-K)t=2\av{c\,\ell\cdot N(Y)} .
\]
For $t\ne0$, setting $\rho=n_0^2 k^2$ reduces the problem to
\begin{equation}
 G(\rho,t)=\rho-K-\frac{2}{t}\av{c\,\ell\cdot N(tlc+W)}=0,\qquad
 G(\rho,0)=\rho-K,\qquad \partial_\rho G(K,0)=1 .
 \label{eq:allbif}
\end{equation}
The numerator is $C^5$ and vanishes to second order at $t=0$,
so the quotient extends as a $C^4$ function. Translation by
$\pi/n_0$ gives $W(-t,k)(y)=W(t,k)(y+\pi/n_0)$, so $G$ is even in $t$.
The implicit function theorem determines a unique
$\rho(t)=\rho(-t)=K+O(t^2)$. Conversely, with $k(t)=\sqrt{\rho(t)}/n_0$,
\eqref{eq:allcompl} and \eqref{eq:allbif} solve the original ODE. The nonzero $n_0$ coefficient forces any
period in $y$ to be a multiple of $2\pi/n_0$. Thus the least physical
period is $2\pi/(n_0 k(t))$.

To pass from the Fourier coefficient $t$ to the measured amplitude, write
$u=(z^{\rm h})_u+t c+W_u$ for the selected component. Its correction
satisfies $W_u'(0)=W_u'(\pi/n_0)=0$ by reflection and periodicity. Thus
for $0<y<\pi/n_0$,
\[
 \begin{aligned}
 |W_u'(y)|&\le\|W_u''\|_\infty\min\{y,\pi/n_0-y\}
              \le C|t|^r\sin(n_0y),\\
 u'(y)&=-n_0t\sin(n_0y)+W_u'(y)<0\qquad(t>0\text{ small}).
 \end{aligned}
\]
The signed quantity $\varepsilon(t)=[u(0)-u(\pi/n_0)]/2$ is odd by half-period
translation, and $\varepsilon'(0)=1$ by \eqref{eq:allcompl}. Hence
$\varepsilon(t)=t+O(t^3)$ is a local coordinate. This proves \eqref{eq:allshape}
and uniqueness up to translation.

\smallskip\noindent\emph{(iii) The period correction for an odd source.}
Since $F$ is odd, $z^{\rm h}=0$. Both $-Y_t$ and
$Y_t(\cdot+\pi/n_0)$ solve the ODE with coefficient $-t$.
Uniqueness gives
\[
 Y_t(y+\pi/n_0)=Y_{-t}(y)=-Y_t(y),\qquad u(0)=\varepsilon .
\]
Now $W=O_{C^2}(t^3)$. With $b_3=D^3F(0)[l,l,l]$, the cubic force has
the expansion
\[
 N(Y)=\frac{t^3}{6}b_3 c^3+O_{C^0}(t^5)
     =\frac{t^3}{24}b_3\big(3c+\cos(3n_0y)\big)+O_{C^0}(t^5).
\]
Oddness and the $C^5$ bound control the Taylor remainder, and inserting
$W$ into the cubic changes it by $O(t^2\|W\|_\infty)=O(t^5)$.
The $n_0$th harmonic in \eqref{eq:allbif} determines the period through
\[
 t(\rho(t)-K)=2\av{c\,\ell\cdot N(Y)}
       =\frac{t^3}{8}\,\ell\cdot b_3+O(t^5),\qquad
 \av{c^2}=\tfrac12 .
\]
Since $t=\varepsilon+O(\varepsilon^3)$, this proves
\eqref{eq:allodd}.

For the restricted assertion of (iii), fix $n_0=1$ and $z^{\rm h}=0$.
Oddness of $F$ preserves the space $Z(-y)=Z(y)=-Z(y+\pi)$.
On this space the projection and the complementary equation use only
\[
 \Pi h=2l\av{c\,\ell\cdot h}\,c,\qquad
 (k^2 I-A)|_{\ker\ell},\qquad n^2k^2 I-A\quad(n=3,5,\ldots).
\]
No constant or even harmonic occurs. The hypotheses on the odd
harmonics give the same uniform inverse estimate as in (ii). Thus \eqref{eq:allcompl}--\eqref{eq:allbif}
apply with $r=3$ and no choice of phase. The amplitude is now
$u(0)=t+O(t^3)$, and $u(0)$ changes sign under the half-period
translation. This proves existence and uniqueness for either signed
amplitude in this space.

For a smooth family $F_q$, the simple eigenvalue, its normalized
eigenvectors and $\Pi(q)$ are smooth in $q$. Since
$\|\Pi(q)-\Pi(q_*)\|\to0$, the map
$I-\Pi(q):\ker\Pi(q_*)\to\ker\Pi(q)$ is an isomorphism for $q$
near $q_*$. The implicit function theorem in
\eqref{eq:allcompl} and \eqref{eq:allbif} thus gives smooth
dependence on $(q,t)$, and hence on $(q,\varepsilon)$. For $n_0=1$,
\eqref{eq:introHthree} and $\ell=\sigma_l G_0l/\chi$ give
\[
 k_\varepsilon(q_*)^2
   =K+\frac{H_3}{8\chi}\varepsilon^2+O(\varepsilon^4),\qquad
 \left.\partial_q k_\varepsilon(q)^2\right|_{(0,q_*)}=K'(q_*).
\]
If $H_3\ne0$, the first function is even with nonzero derivative
in $\varepsilon^2$ at zero. Inverting it gives the stated side of
$K$ and the amplitude. If $K'(q_*)\ne0$, solve
$k_\varepsilon(q)^2=k_0^2$ by the implicit function theorem and
restrict the solution to $q(\varepsilon)\in I$.

Finally let $\mu$ be a common distribution as in (ii). For the
wave at $k_\varepsilon$ obtained there, linearity of the source
in $\mu$ gives
\[
 \vartheta=\frac{k_0^2}{k_\varepsilon^2}=1+O(\varepsilon^2),
 \qquad -k_0^2Z_\varepsilon''=\vartheta F_\mu(Z_\varepsilon)
       =F_{\vartheta\mu}(Z_\varepsilon).
\]
Hence $Z_\varepsilon(k_0x)$ has period $P_0$ and $\vartheta\mu\to\mu$.
\end{proof}

\begingroup
\linespread{1}\selectfont

\endgroup

\begin{thebibliography}{99}
\setlength{\itemsep}{0.5pt plus 0.2pt minus 0.2pt}

\bibitem{BA} J. Ben-Artzi, Instability of nonmonotone magnetic equilibria of the relativistic Vlasov--Maxwell system, \emph{Nonlinearity} \textbf{24} (2011), 3353--3389. \Doi{10.1088/0951-7715/24/12/004}.

\bibitem{BAgeneral} J. Ben-Artzi, Instability of nonsymmetric nonmonotone equilibria of the Vlasov--Maxwell system, \emph{J. Math. Phys.} \textbf{52} (2011), 123703. \Doi{10.1063/1.3670874}.
\href{https://arxiv.org/abs/1104.5277}{arXiv:1104.5277}.

\bibitem{BAHolding} J. Ben-Artzi and T. Holding, Instabilities of the relativistic Vlasov--Maxwell system on unbounded domains, \emph{SIAM J. Math. Anal.} \textbf{49} (2017), 4024--4063. \Doi{10.1137/15M1025396}.

\bibitem{BD} R. L. Berger and R. C. Davidson, Equilibrium and stability of large-amplitude magnetic Bernstein--Greene--Kruskal waves, \emph{Phys. Fluids} \textbf{15} (1972), 2327--2340. \Doi{10.1063/1.1693876}.

\bibitem{BGHP} D. Bian, E. Grenier, W. Huang and B. Pausader, Stability and instability of small BGK waves, arXiv:2601.10030 (2026).
\href{https://arxiv.org/abs/2601.10030v2}{Version~2} and
\href{https://arxiv.org/abs/2601.10030v3}{version~3}.

\bibitem{BGK} I. B. Bernstein, J. M. Greene and M. D. Kruskal, Exact nonlinear plasma oscillations, \emph{Phys. Rev.} \textbf{108} (1957), 546--550. \Doi{10.1103/PhysRev.108.546}.

\bibitem{Danielson} J. R. Danielson, F. Anderegg and C. F. Driscoll, Measurement of Landau damping and the evolution to a BGK equilibrium, \emph{Phys. Rev. Lett.} \textbf{92} (2004), 245003. \Doi{10.1103/PhysRevLett.92.245003}.

\bibitem{Davidson} R. C. Davidson, D. A. Hammer, I. Haber and C. E. Wagner, Nonlinear development of electromagnetic instabilities in anisotropic plasmas, \emph{Phys. Fluids} \textbf{15} (1972), 317--333. \Doi{10.1063/1.1693910}.

\bibitem{Fried} B. D. Fried, Mechanism for instability of transverse plasma waves, \emph{Phys. Fluids} \textbf{2} (1959), 337. \Doi{10.1063/1.1705933}.

\bibitem{Ghizzo} A. Ghizzo, On the multistream approach of relativistic Weibel instability. II. Bernstein--Greene--Kruskal-type waves in magnetic trapping, \emph{Phys. Plasmas} \textbf{20} (2013), 082110. \Doi{10.1063/1.4817751}.

\bibitem{GL} Y. Guo and Z. Lin, The existence of stable BGK waves, \emph{Comm. Math. Phys.} \textbf{352} (2017), 1121--1152. \Doi{10.1007/s00220-017-2873-2}.

\bibitem{GSperiodic} Y. Guo and W. A. Strauss, Instability of periodic BGK equilibria, \emph{Comm. Pure Appl. Math.} \textbf{48} (1995), 861--894. \Doi{10.1002/cpa.3160480803}.

\bibitem{GSmagnetic} Y. Guo and W. A. Strauss, Magnetically created instability in a collisionless plasma, \emph{J. Math. Pures Appl.} \textbf{79} (2000), 975--1009. \Doi{10.1016/S0021-7824(00)01186-7}.

\bibitem{HM} M. Had\v zi\'c and M. Moreno, On absence of embedded eigenvalues and stability of BGK waves, \emph{Ann. Henri Poincar\'e} (2026). \Doi{10.1007/s00023-026-01692-1}.

\bibitem{LinDouble} Z. Lin, Instability of periodic BGK waves, \emph{Math. Res. Lett.} \textbf{8} (2001), 521--534. \Doi{10.4310/MRL.2001.v8.n4.a11}.

\bibitem{LinHam} Z. Lin, Linear instability of Vlasov--Maxwell systems revisited---a Hamiltonian approach, \emph{Kinet. Relat. Models} \textbf{15} (2022), 663--679. \Doi{10.3934/krm.2021048}.
\href{https://arxiv.org/abs/2107.12441}{arXiv:2107.12441}.

\bibitem{LS} Z. Lin and W. A. Strauss, Linear stability and instability of relativistic Vlasov--Maxwell systems, \emph{Comm. Pure Appl. Math.} \textbf{60} (2007), 724--787. \Doi{10.1002/cpa.20158}.

\bibitem{LSnonlinear} Z. Lin and W. A. Strauss, Nonlinear stability and instability of relativistic Vlasov--Maxwell systems, \emph{Comm. Pure Appl. Math.} \textbf{60} (2007), 789--837. \Doi{10.1002/cpa.20161}.

\bibitem{sharp} Z. Lin and W. A. Strauss, A sharp stability criterion for the Vlasov--Maxwell system, \emph{Invent. Math.} \textbf{173} (2008), 497--546. \Doi{10.1007/s00222-008-0122-1}.
\href{https://arxiv.org/abs/physics/0702023}{arXiv:physics/0702023}.

\bibitem{LZ} Z. Lin and C. Zeng, Small BGK waves and nonlinear Landau damping,
\emph{Comm. Math. Phys.} \textbf{306} (2011), 291--331. \Doi{10.1007/s00220-011-1246-5}.

\bibitem{ONeil} T. O'Neil, Collisionless damping of nonlinear plasma oscillations, \emph{Phys. Fluids} \textbf{8} (1965), 2255--2262. \Doi{10.1063/1.1761193}.

\bibitem{Penrose} O. Penrose, Electrostatic instabilities of a uniform non-Maxwellian plasma, \emph{Phys. Fluids} \textbf{3} (1960), 258--265. \Doi{10.1063/1.1706024}.

\bibitem{Weder} R. Weder, Asymptotic stability of Bernstein--Greene--Kruskal (BGK) waves, Landau damping, and scattering theory, \href{https://arxiv.org/abs/2606.16194}{arXiv:2606.16194} (2026).

\bibitem{Weibel} E. S. Weibel, Spontaneously growing transverse waves in a plasma due to an anisotropic velocity distribution, \emph{Phys. Rev. Lett.} \textbf{2} (1959), 83--84. \Doi{10.1103/PhysRevLett.2.83}.

\end{thebibliography}
\end{document}